\documentclass[aap,reqno,preprint]{imsart}

\RequirePackage{amsthm,amsmath,amsfonts,amssymb,mathtools}
\RequirePackage[authoryear,round,semicolon]{natbib}
\RequirePackage[hidelinks]{hyperref}
\RequirePackage{etoolbox}
\makeatletter
\AtBeginEnvironment{thebibliography}{%
  \let\NAT@openbibtrue\NAT@openbibfalse
  \NAT@openbibfalse
}
\makeatother
\startlocaldefs
\usepackage{microtype}
\usepackage{mathrsfs}
\usepackage{tikz}
\usetikzlibrary{arrows.meta,calc,shapes.symbols,decorations.pathreplacing}
\newtheorem{theorem}{\textsc{Theorem}}
\newtheorem*{theorem*}{\textsc{Theorem}}

\newtheorem{proposition}{\textsc{Proposition}}[section]
\newtheorem{lemma}[proposition]{\textsc{Lemma}}
\numberwithin{equation}{section}
\renewcommand{\proofname}{\textsc{Proof}}

\usepackage{tcolorbox}
\tcbuselibrary{skins,breakable}

\newtcolorbox{auctioneeranswer}{
    enhanced,
    title={Walras's auctioneer and the Invisible Hand},
    fonttitle=\large\bfseries,
    coltitle=white,
    colbacktitle=teal!45!black,
    colframe=teal!45!black,
    colback=teal!3!white,
    boxrule=1pt,
    borderline west={3pt}{0pt}{teal!65!black},
    arc=1.5mm,
    left=10pt, right=10pt, top=8pt, bottom=8pt,
    toptitle=6pt, bottomtitle=6pt,
    before skip=14pt, after skip=14pt
}

\newtcolorbox{simulationbox}{
    enhanced,
    breakable,
    title={A coin-flip example with three commodities},
    fonttitle=\large\bfseries,
    coltitle=white,
    colbacktitle=teal!45!black,
    colframe=teal!45!black,
    colback=teal!3!white,
    boxrule=1pt,
    borderline west={3pt}{0pt}{teal!65!black},
    arc=1.5mm,
    left=10pt, right=10pt, top=5pt, bottom=5pt,
    toptitle=4pt, bottomtitle=4pt,
    before skip=10pt, after skip=14pt}
\theoremstyle{plain}
\newcommand{\HHr}{\HH^{\rt}}                
\newcommand{\WSfr}{\WSf^{\rt}}              
\newcommand{\mzbfr}{\widehat{\mathbf z}^{\mathrm b\rt}} 

\newcommand{\R}{\mathbb R}
\newcommand{\E}{\mathbb E}
\newcommand{\PP}{\mathbb P}
\newcommand{\too}{\rightrightarrows}        
\newcommand{\zd}{\zeta}                     
\newcommand{\zds}{\zd^{*}}                  
\newcommand{\zdi}{\zd^{1}}                  
\newcommand{\zdii}{\zd^{2}}                 
\newcommand{\zdc}[1]{\zd^{#1}}              
\newcommand{\zdd}{\zd^{\mathrm d}}          
\newcommand{\zdB}[1]{\zd_{#1}}              
\newcommand{\zde}[1]{\zd_{#1}}              
\newcommand{\zdcut}{\zd_{p}}                
\newcommand{\rt}{\star}
\newcommand{\mzb}{\mathbf z^{\mathrm b}}    
\newcommand{\mzbr}{\mathbf z^{\mathrm b\rt}} 
\newcommand{\mzbf}{\widehat{\mathbf z}^{\mathrm b}} 
\newcommand{\mg}{\mathbf g}                 
\newcommand{\mgs}{\mathbf g^{*}}            
\newcommand{\ZB}{\mathscr Z}                
\newcommand{\EZB}{\mathbf Z}                
\newcommand{\NZB}{\xi}                      
\newcommand{\LZB}{\widehat{\mathbf Z}}      
\newcommand{\ZBr}{\ZB^{\rt}}                
\newcommand{\TNZB}{\widetilde\xi}           
\newcommand{\WW}{\mathbb W}                 
\newcommand{\WS}{\mathcal W}                
\newcommand{\WSo}{\mathcal W^{\circ}}       
\newcommand{\WSf}{\widehat{\mathcal W}}     
\newcommand{\WSr}{\mathcal W^{\rt}}         
\newcommand{\ES}{\mathcal E}                
\newcommand{\ESr}{\mathcal E^{\rt}}         
\newcommand{\SP}{\Sigma}                    
\newcommand{\CS}{\mathcal C}                
\newcommand{\CSr}{\mathcal C^{\rt}}         
\newcommand{\GS}{\Gamma}                    
\newcommand{\GSr}{\Gamma^{\rt}}             
\newcommand{\HH}{\mathcal H}                
\newcommand{\IH}{\mathcal F}                
\newcommand{\IHr}{\mathcal F^{\rt}}         
\newcommand{\BPr}{P^{\rt}}                  
\newcommand{\predr}{\hat p^{\rt}}           
\newcommand{\tol}{\varepsilon}              
\newcommand{\gtol}{\boldsymbol{\varepsilon}} 
\newcommand{\ud}{\mathrm d}                 
\newcommand{\one}{\mathbf 1}
\newcommand{\norm}[1]{\lVert{#1}\rVert}
\DeclareMathOperator*{\argmin}{arg\,min}
\DeclareMathOperator*{\argmax}{arg\,max}
\DeclareMathOperator{\conv}{conv}
\DeclareMathOperator{\dist}{dist}

\makeatletter
\newcommand{\unbroken}{%
	\interlinepenalty\@M \postdisplaypenalty\@M
	\interdisplaylinepenalty\@M \@itempenalty\@M}
\pretocmd{\@makefntext}{\postdisplaypenalty\@M}{}{}
\makeatother
\AtBeginEnvironment{theorem}{\unbroken}
\AtBeginEnvironment{theorem*}{\unbroken}
\AtBeginEnvironment{proposition}{\unbroken}
\AtBeginEnvironment{lemma}{\unbroken}
\AtBeginEnvironment{corollary}{\unbroken}
\endlocaldefs

\begin{document}
\begin{frontmatter}

	\title{Invisible Hand Theorem at Walras's Bourse}

	\begin{aug}
		\author[A]{\fnms{Rabee}~\snm{Tourky}%
			\ead[label=e1]{rabee.tourky@anu.edu.au}}
		\author[B]{\fnms{Nicholas~C.}~\snm{Yannelis}%
			\ead[label=e2]{nicholas-yannelis@uiowa.edu}}

		\address[A]{Research School of Economics,
			Australian National University,
			Canberra ACT 2601, Australia%
			\printead[presep={,\ }]{e1}}
		\address[B]{Department of Economics, Tippie College of Business,
			University of Iowa,
			Iowa City, Iowa 52242, USA%
			\printead[presep={,\ }]{e2}}
	\end{aug}

	\begin{abstract}
		L\'eon Walras described t\^atonnement as \emph{groping}
		towards equilibrium without conscious direction amid
		the hustle and bustle of the bourse, where prices are
		\emph{cri\'es au hasard} (called out at random). Friedrich
		Hayek developed the informational dimension, with his
		thesis interpreted as stating that prices transmit
		information about aggregate relative scarcity and no
		more, and that the ever-changing economy cannot be
		evaluated or resampled at will. Modelling Walras's groping and
		Hayek's \emph{invisibility} at the level of generality
		of classical general equilibrium theory has remained
		largely unresolved. It is perhaps the most important
		open problem in economics.

		In this paper we develop a stochastic model of Walras's
		bourse and prove an Invisible Hand theorem for that model
		that gives a purely frequentist
		formulation of groping by Walras's auctioneer and of Hayek's
		invisibility, and applies to every aggregate economy of
		\mbox{Debreu~(1959, \S5.6)}.

		A coin-flip example involving two well-behaved economies
		with three commodities, randomised as in
		\mbox{Green and Majumdar~(1975)}, shows the generality of
		our result relative to the classical stability literature.
		We also use the Debreu--Sonnenschein--Mantel theorem to provide
		stronger invisibility results in a more specific setting of
		a disaggregated economy, where the disaggregation is not
		observed.
	\end{abstract}


	\setpkgattr{keyword}{JEL}{JEL classification.}  

\end{frontmatter}

\section{Introduction}

\citeauthor{debreu1959}'s \emph{Theory of Value} is the axiomatic
formalisation of the Walrasian model of general equilibrium. We regard the
following two questions as a purely frequentist formulation, at the aggregate
level, of the foundational problem of explaining competitive prices
\citep{walras1874,debreu1959}. Both questions have remained largely unresolved.
\begin{enumerate}
	\renewcommand{\labelenumi}{\Alph{enumi}.}
	\item \emph{Under what conditions can a statistician equipped with a single
		      estimation procedure learn free-disposal equilibrium prices
		      of an arbitrary economy in the sense of
		      \mbox{\citet[\S5.6]{debreu1959}} from observations
		      consistent in expectation with its aggregate excess demand
		      correspondence?}
	\item \emph{What then remains empirically invisible to a frequentist
		      about the aggregate economy, and what remains invisible
		      even when the distribution of the observations is known?}
\end{enumerate}

The first question is initiated by \citeauthor{walras1874}'s
\citeyearpar{walras1874} groping for
equilibrium. In using the term \emph{groping}, we have in mind
\citeauthor{jaffe1983}'s \citeyearpar[Ch.~8]{jaffe1983}
description of Walras's t\^atonnement as groping without
conscious direction.\footnote{~See also
	\citet[p.~170]{walras1954}, in William Jaff\'e's
	translation, and \citet{walker1996}.}
Walras's narrative was reformulated by
\citet[pp.~269--271]{samuelson1947} in terms of the
dynamic stability of competitive equilibrium. Global stability of
Samuelson's price adjustment process requires strong additional
assumptions on the Walrasian
model.\footnote{~\citealp[See also][]{arrowblockhurwicz1959,%
		mckenzie1960,uzawa1960,fisher1983,champsaurcornet1990,%
		keisler1996,ermolievkeyzernorkin2000,balasko2007}.}
Price formation was later formulated by \citet[p.~43]{arrow1959} in terms of a
microfoundation for who sets price, which provides a foundation for
Walrasian equilibrium in terms of other, informationally demanding,
solution concepts such as Nash
equilibrium.\footnote{~\citealp[See also][]{shapleyshubik1977,%
		mascolell1983,novsheksonnenschein1983,gale1986,gale2000,%
		dubeygeanakoplos2003}.}

The second, invisibility, question is initiated in Hayek's debates on
socialist calculation.\footnote{~\citealp[See][]{hayek1935,hayek1937,%
		hayek1940,hayek1945,lange1936,lange1937,dickinson1933,dickinson1939}.}
In our interpretation, Hayek's thesis is that prices are the exclusive
transmitters of information about aggregate relative scarcity
\citep[cf.][p.~1]{scarf1973} and transmit no more
\citep[p.~527]{hayek1945}, and that the
ever-changing economy is no oracle \citep[pp.~523--524]{hayek1945}, that is,
not some function that can be evaluated or resampled at will.
It is an informational question that has, in various forms, received
attention in the literature.\footnote{~\citealp[See, for example,][]{%
		hurwicz1972,mountreiter1974,jordan1982,jordan1985,jordanradner1982,%
		vives1993,maskin2015}.}
Our main results here remain at the aggregate level. However, we do elaborate
with a thought experiment on
disaggregation that assigns consumers to the bourse at
random \citep{keisler1996}. Using the ``anything goes''
theorem of Debreu--Sonnenschein--Mantel,\footnote{~\citealp[See][]{%
		sonnenschein1972,mantel1974,debreu1974}.}
we strengthen the notion of invisibility, in a
specialised model, in terms of the dispersed information of Hayek
and contribute to the discussion of the empirical content of general
equilibrium theory.\footnote{~\citealp[See also][]{hildenbrand1994,%
		balasko2004,chiapporiekelandkublerpolemarchakis2004,chiappori2026}.}

What is the story behind the theorems we prove?
The sole primitive of our model is Walras's bourse, a general stochastic
process of prices and reported imbalances satisfying Walras's law
in expectation and a moment condition.
Infinitely many aggregate economies of \citet{debreu1959}
are \emph{consistent in expectation} with Walras's bourse, and the purpose is
to learn and form a connected set of free-disposal equilibria common to these.

\begin{enumerate}
	\item \textsc{The scene} of the Invisible Hand theorem is a bourse
	      we call a \emph{general study} (or a \emph{study}). By this we
	      mean that, with probability one, the bourse prices visit every
	      neighbourhood of every price infinitely often.
	      We interpret a study in terms of Walras's narrative.
	      On entering the Bourse one hears at first only a confused
	      clamour (\emph{une clameur confuse}) and sees only a disorderly
	      movement (\emph{un mouvement d\'esordonn\'e})
	      \citep[\S~42]{walras1874}.
	      We may think of the prices in a study as those
	      called out at random (\emph{cri\'es au hasard}) by Walras's
	      criers amid this clamour \citep[\S~125]{walras1874}.

	\item \textsc{Walras's auctioneer} is divided into two informationally
	      separate frequentist parts. The first is a deterministic
	      \emph{groping rule} (a \emph{groping}) and the second is a
	      \emph{purely frequentist statistician}
	      (or \emph{our statistician}). The groping is a distribution-free
	      rule that, applied to any bourse, \emph{retains} a bourse price
	      and its report when the price comes within a predetermined
	      vanishing tolerance of the statistician's prediction.
	      The statistician \emph{observes} the retained prices and
	      reports alone. The statistician fits a Debreu aggregate economy
	      to these observations using a single estimator that takes the
	      average of the reports at nearby prices. The statistician's
	      \emph{prediction} is a free-disposal equilibrium price of the
	      fitted economy.

	\item \textsc{A recursively retained bourse} is obtained by jointly
	      applying the two frequentist parts of Walras's auctioneer to
	      a study.
	      The groping rule retains some of the bourse prices with their
	      reports, discarding the others.
	      The statistician observes only what is retained.
	      The prediction made from what has been retained determines the
	      next price and report that the groping rule retains, and these
	      enter the next prediction.
	      What is retained is a bourse in its own right.
	      What is not retained is costless chatter.
	      The \emph{observed prices} are the bourse prices that are retained.
\end{enumerate}

\begin{samepage}
	We prove in the Invisible Hand theorem (Theorem~\ref{thm:hand}):
	\begin{list}{\Roman{enumi}.}{\usecounter{enumi}%
			\settowidth{\labelwidth}{III.}%
			\setlength{\leftmargin}{\labelwidth}%
			\addtolength{\leftmargin}{\labelsep}%
			\setlength{\itemsep}{0pt}\setlength{\parsep}{0pt}}
		\item \textsc{Learning and price formation.} For every groping rule
		      and every study, the observed prices and the predictions have,
		      almost surely, the same nonempty connected set of cluster
		      points. Each point of this connected set is a free-disposal
		      equilibrium price of every aggregate economy consistent in
		      expectation with the study. Such prices form the
		      \emph{Walrasian set} of the study.
		      \begin{itemize}
			      \item If the set of free-disposal equilibrium prices
			            of some economy consistent in expectation with the
			            study is finite or, more generally, totally
			            disconnected, then the observed prices converge
			            almost surely to one of them.
			      \item If there is no groping rule and the statistician
			            observes the whole study, then the predictions
			            approach the Walrasian set of the study and the
			            bourse prices continue to visit every neighbourhood
			            of every price.
		      \end{itemize}

		\item \textsc{Frequentist invisibility.} By this we mean that every
		      price outside the Walrasian set of the study has a
		      neighbourhood which, almost surely, the observed prices visit
		      only finitely often. A price has such a neighbourhood if and
		      only if it lies outside the Walrasian set of the retained
		      bourse, which is contained in that of the study.

		\item \textsc{Implementability.} Every aggregate economy of
		      \citet{debreu1959} is consistent in expectation with some
		      study.
	\end{list}
\end{samepage}

The study condition is necessary for such a universally applicable
theorem (Lemma~\ref{lem:study-necessary}).
Learning and implementability imply the aggregate existence
theorem of \citet[Section~5.6]{debreu1959} and give it an
institutional interpretation. Our estimator is a statistical
implementation of the ``central idea'' of Debreu's proof
\citep[p.~83]{debreu1959}.

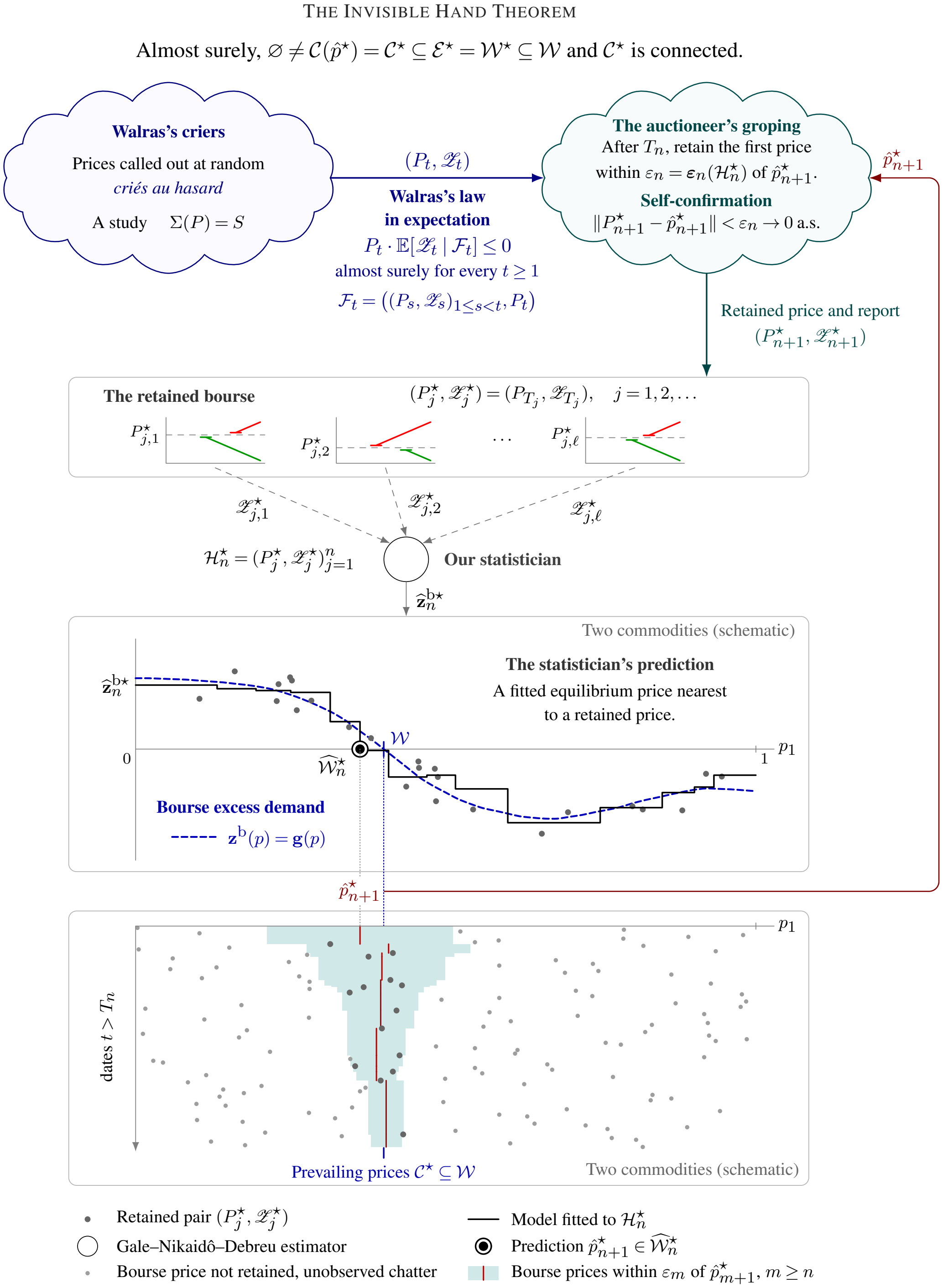
\begin{figure}[p]
	\centering
	\resizebox{!}{0.82\textheight}{%
		\begin{tikzpicture}[>=Latex,line cap=round,line join=round,x=1.09cm,y=0.82cm,
				font=\footnotesize,
				bid/.style={green!60!black,thick}, ask/.style={red,thick},
				flow/.style={->,black!55}, info/.style={->,dashed,black!55},
				fit/.style={thick}, obs/.style={fill=black!60,draw=none},
				lg/.style={anchor=west,inner sep=1pt},
				voice/.style={blue!48!black}, choice/.style={teal!55!black},
				law/.style={blue!50!black}, prediction/.style={red!50!black},
				boursecurve/.style={blue!73!black,line width=0.95pt,dash pattern=on 3pt off 1.8pt},
				heading/.style={font=\footnotesize\bfseries,inner sep=1pt},
				rain/.style={fill=black!38,draw=none},
				band/.style={fill=teal!18,draw=none},
				held/.style={red!70!black,line width=0.7pt},
				limit/.style={blue!73!black,line width=0.5pt,densely dotted},
				story/.style={cloud,cloud puffs=14,cloud puff arc=110,aspect=1.78,
						minimum width=5.98cm,minimum height=3.42cm,inner sep=0pt,semithick}]
			\node[font=\small\scshape,black!85] at (0.25,2.54)
			{The Invisible Hand Theorem};
			\node[font=\normalsize,inner sep=1pt] at (0.25,1.65)
			{Almost surely, $\varnothing\ne\CS(\predr)=\CSr\subseteq\ESr=\WSr\subseteq\WS$
				and $\CSr$ is connected.};

			\node[story,draw=blue!48!black,fill=blue!2] (Criers) at (-4.21,-1.11) {};
			\node[heading,voice] at (-4.21,-0.09) {Walras's criers};
			\node[inner sep=0pt] at (-4.21,-0.79) {Prices called out at random};
			\node[inner sep=0pt,voice] at (-4.21,-1.32) {\emph{cri\'es au hasard}};
			\node[inner sep=0pt] at (-4.21,-2.11) {A study $\quad\SP(P)=S$};

			\node[story,draw=teal!60!black,fill=teal!3] (Rule) at (4.64,-1.11) {};
			\node[heading,choice] at (4.64,0.00) {The auctioneer's groping};
			\node[align=center,inner sep=0pt] at (4.64,-0.78)
			{After $T_n$, retain the first price\\[2pt]
				within $\tol_n=\gtol_n(\HHr_n)$ of $\predr_{n+1}$.};
			\node[heading,choice] at (4.64,-1.60) {Self-confirmation};
			\node[inner sep=0pt] at (4.64,-2.12)
			{$\norm{\BPr_{n+1}-\predr_{n+1}}<\tol_n\to 0\;\text{a.s.}$};

			\draw[law,thick,-{Latex[length=2.2mm]}] (Criers.east) -- (Rule.west)
			node[midway,above=2pt,inner sep=1pt,font=\small] {$(P_t,\ZB_t)$};

			\node[heading,law,align=center] at (0.215,-1.80)
			{Walras's law\\[1pt]in expectation};
			\node[law,inner sep=0pt,font=\small] at (0.215,-2.62)
			{$P_t\cdot\E[\ZB_t\mid\IH_t]\le 0$};
			\node[law,inner sep=0pt] at (0.215,-3.17)
			{almost surely for every $t\ge 1$};
			\node[law,inner sep=0pt] at (0.215,-3.83)
			{$\IH_t=\bigl((P_s,\ZB_s)_{1\le s<t},P_t\bigr)$};

			\draw[choice,thick,-{Latex[length=2.3mm]}] (Rule.south) -- (4.64,-5.47)
			node[pos=0.51,right=6pt,inner sep=1pt,align=center,choice]
				{Retained price and report\\[2pt]$(\BPr_{n+1},\ZBr_{n+1})$};

			\draw[black!30,rounded corners=4pt] (-5.85,-7.65) rectangle (6.32,-5.47);
			\node[heading,black!80,anchor=west] at (-5.32,-5.88) {The retained bourse};
			\node at (2.12,-5.88)
			{$(\BPr_j,\ZBr_j)=(P_{T_j},\ZB_{T_j}),\quad j=1,2,\ldots$};
			\begin{scope}[shift={(-4.25,-7.35)},xscale=1.25,yscale=1.00]
				\draw[black!50] (0,1) -- (0,0) -- (1.3,0);
				\draw[black!50,dashed] (0,0.62) -- (1.3,0.62);
				\draw[bid] (0.524,0.57) -- (1.24,0.06);
				\draw[bid] (0.454,0.57) -- (0.594,0.57);
				\draw[ask] (0.917,0.67) -- (1.24,0.9);
				\draw[ask] (0.847,0.67) -- (0.987,0.67);
				\node[anchor=east,inner sep=1pt,font=\scriptsize]
				at (-0.04,0.62) {$\BPr_{j,1}$};
			\end{scope}
			\begin{scope}[shift={(-1.45,-7.35)},xscale=1.25,yscale=1.00]
				\draw[black!50] (0,1) -- (0,0) -- (1.3,0);
				\draw[black!50,dashed] (0,0.34) -- (1.3,0.34);
				\draw[bid] (0.917,0.29) -- (1.24,0.06);
				\draw[bid] (0.847,0.29) -- (0.987,0.29);
				\draw[ask] (0.524,0.39) -- (1.24,0.9);
				\draw[ask] (0.454,0.39) -- (0.594,0.39);
				\node[anchor=east,inner sep=1pt,font=\scriptsize]
				at (-0.04,0.34) {$\BPr_{j,2}$};
			\end{scope}
			\begin{scope}[shift={(2.65,-7.35)},xscale=1.25,yscale=1.00]
				\draw[black!50] (0,1) -- (0,0) -- (1.3,0);
				\draw[black!50,dashed] (0,0.56) -- (1.3,0.56);
				\draw[bid] (0.608,0.51) -- (1.24,0.06);
				\draw[bid] (0.538,0.51) -- (0.678,0.51);
				\draw[ask] (0.833,0.61) -- (1.24,0.9);
				\draw[ask] (0.763,0.61) -- (0.903,0.61);
				\node[anchor=east,inner sep=1pt,font=\scriptsize]
				at (-0.04,0.56) {$\BPr_{j,\ell}$};
			\end{scope}
			\node at (1.3,-6.85) {$\cdots$};
			\node[draw,circle,minimum size=0.8cm,inner sep=0pt] (W)
			at (-0.3,-9.45) {};
			\node[anchor=west,black!75,font=\footnotesize\bfseries] at ($(W.east)+(0.15,0)$)
			{Our statistician};
			\node[anchor=east,inner sep=1pt] at (-1.10,-9.47)
			{$\HHr_n=(\BPr_j,\ZBr_j)_{j=1}^{n}$};
			\draw[info] (-3.44,-7.45) -- (W.north west)
			node[pos=0.34,anchor=north east,inner sep=2pt,black] {$\ZBr_{j,1}$};
			\draw[info] (-0.64,-7.45) -- (W.north)
			node[pos=0.53,right=2pt,black] {$\ZBr_{j,2}$};
			\draw[info] (3.46,-7.45) -- (W.north east)
			node[pos=0.34,anchor=north west,inner sep=3pt,black]
			{$\ZBr_{j,\ell}$};
			\draw[flow] (W.south) -- (-0.3,-10.70)
			node[pos=0.5,right=2pt,black] {$\mzbfr_n$};
			\draw[black!30,rounded corners=4pt] (-5.85,-16.28)
			rectangle (6.32,-10.70);
			\draw[black!50] (-4.75,-13.60) -- (5.75,-13.60);
			\draw[black!50] (-4.75,-16.03) -- (-4.75,-11.19);
			\draw[black!50] (5.45,-13.60) ++(0,-0.07) -- ++(0,0.14);
			\node[anchor=west,inner sep=2pt] at (5.75,-13.60) {$p_1$};
			\node[anchor=east,black!60] at (6.20,-11.03)
			{Two commodities (schematic)};
			\node[anchor=north east,inner sep=2pt,font=\scriptsize]
			at (-4.75,-13.60) {$0$};
			\node[anchor=north west,inner sep=2pt,font=\scriptsize]
			at (5.45,-13.60) {$1$};
			\draw[boursecurve] plot[smooth] coordinates {
					(-4.75,-12.05) (-4.55,-12.05) (-4.34,-12.06) (-4.14,-12.07)
					(-3.93,-12.08) (-3.73,-12.10) (-3.53,-12.12) (-3.32,-12.14)
					(-3.12,-12.17) (-2.91,-12.20) (-2.71,-12.24) (-2.51,-12.29)
					(-2.30,-12.37) (-2.10,-12.46) (-1.89,-12.57) (-1.69,-12.69)
					(-1.49,-12.82) (-1.28,-12.99) (-1.08,-13.19) (-0.87,-13.39)
					(-0.67,-13.60) (-0.47,-13.81) (-0.26,-14.03) (-0.06,-14.24)
					(0.15,-14.41) (0.35,-14.55) (0.55,-14.69) (0.76,-14.80)
					(0.96,-14.89) (1.17,-14.95) (1.37,-15.01) (1.57,-15.07)
					(1.78,-15.10) (1.98,-15.12) (2.19,-15.12) (2.39,-15.08)
					(2.59,-15.04) (2.80,-14.98) (3.00,-14.93) (3.21,-14.87)
					(3.41,-14.79) (3.61,-14.72) (3.82,-14.66) (4.02,-14.60)
					(4.23,-14.54) (4.43,-14.49) (4.63,-14.46) (4.84,-14.47)
					(5.04,-14.48) (5.25,-14.50) (5.45,-14.52)};
			\node[heading,blue!65!black] at (-3.02,-14.86) {Bourse excess demand};
			\draw[boursecurve] (-4.15,-15.52) -- (-3.40,-15.52);
			\node[blue!65!black,anchor=west,inner sep=0pt] at (-3.24,-15.52)
			{$\mzb(p)=\mg(p)$};
			\draw[blue!73!black,thick] (-0.67,-13.60) ++(0,-0.16) -- ++(0,0.32);
			\node[blue!65!black,anchor=south west,inner sep=1.5pt] at (-0.62,-13.56)
			{$\WS$};
			\foreach \x/\y in {
					-3.70/-12.50, -3.12/-11.90, -2.43/-12.55, -2.40/-12.18,
					-2.21/-12.03, -2.18/-12.10, -2.10/-12.75, -1.86/-12.54,
					-1.24/-13.12, -0.88/-13.36, -0.30/-14.42, -0.10/-13.87,
					-0.09/-14.01, 0.17/-14.03, 0.19/-14.74, 0.22/-14.21,
					0.80/-14.92, 1.93/-15.45, 2.36/-14.98, 3.42/-14.85,
					3.59/-14.92, 4.24/-14.94, 4.63/-14.14, 4.89/-14.20}
			\path[obs] (\x,\y) circle (1.5pt);
			\draw[fit]
			(-4.75,-12.20) -- (-3.41,-12.20) -- (-3.41,-12.28) --
			(-2.77,-12.28) -- (-2.77,-12.32) -- (-2.41,-12.32) --
			(-2.41,-12.32) -- (-2.31,-12.32) -- (-2.31,-12.32) --
			(-2.20,-12.32) -- (-2.20,-12.36) -- (-2.14,-12.36) --
			(-2.14,-12.36) -- (-1.98,-12.36) -- (-1.98,-12.36) --
			(-1.55,-12.36) -- (-1.55,-13.00) -- (-1.06,-13.00) --
			(-1.06,-13.63) -- (-0.59,-13.63) -- (-0.59,-14.21) --
			(-0.20,-14.21) -- (-0.20,-14.21) -- (-0.10,-14.21) --
			(-0.10,-14.21) -- (0.04,-14.21) -- (0.04,-14.17) --
			(0.18,-14.17) -- (0.18,-14.17) -- (0.21,-14.17) --
			(0.21,-14.17) -- (0.51,-14.17) -- (0.51,-14.47) --
			(1.37,-14.47) -- (1.37,-15.21) -- (2.15,-15.21) --
			(2.15,-15.21) -- (2.89,-15.21) -- (2.89,-14.88) --
			(3.50,-14.88) -- (3.50,-14.88) -- (3.91,-14.88) --
			(3.91,-14.55) -- (4.44,-14.55) -- (4.44,-14.43) --
			(4.76,-14.43) -- (4.76,-14.17) -- (5.45,-14.17);
			\node[anchor=east,inner sep=1pt] at (-4.80,-12.20) {$\mzbfr_n$};
			\draw[fit,fill=white] (-1.06,-13.60) circle (4pt);
			\fill (-1.06,-13.60) circle (2.4pt);
			\node[anchor=north east,inner sep=2pt] at (-1.20,-13.64) {$\WSfr_n$};
			\node[heading,black!80] at (3.05,-11.78) {The statistician's prediction};
			\node[align=center,inner sep=0pt] at (3.05,-12.62)
			{A fitted equilibrium price nearest\\[1pt]to a retained price.};
			\draw[black!50,densely dotted] (-1.06,-13.60) -- (-1.06,-16.40);
			\node[inner sep=1.5pt,prediction] (P) at (-1.06,-16.71) {$\predr_{n+1}$};

			\draw[prediction,semithick,solid,-{Latex[length=2.15mm]},rounded corners=5pt]
			(P.east) -- (8.46,-16.71) -- (8.46,-1.11) -- (Rule.east)
			node[midway,above=2pt,inner sep=1pt,prediction] {$\predr_{n+1}$};

			\draw[black!30,rounded corners=4pt] (-5.85,-23.14) rectangle (6.32,-17.14);
			\fill[band] (-2.59,-17.470) rectangle (0.47,-17.863);
			\fill[band] (-1.94,-17.863) rectangle (0.75,-18.059);
			\fill[band] (-1.88,-18.059) rectangle (0.49,-18.138);
			\fill[band] (-1.74,-18.138) rectangle (0.34,-18.648);
			\fill[band] (-1.64,-18.648) rectangle (0.20,-18.766);
			\fill[band] (-1.53,-18.766) rectangle (0.09,-18.805);
			\fill[band] (-1.43,-18.805) rectangle (-0.01,-18.923);
			\fill[band] (-1.35,-18.923) rectangle (-0.10,-19.316);
			\fill[band] (-1.27,-19.316) rectangle (-0.17,-19.708);
			\fill[band] (-1.27,-19.708) rectangle (-0.31,-20.297);
			\fill[band] (-1.22,-20.297) rectangle (-0.36,-20.533);
			\fill[band] (-1.17,-20.533) rectangle (-0.42,-20.651);
			\fill[band] (-1.12,-20.651) rectangle (-0.46,-20.847);
			\fill[band] (-0.92,-20.847) rectangle (-0.34,-22.025);
			\fill[band] (-0.88,-22.025) rectangle (-0.37,-22.300);
			\draw[held] (-1.06,-17.470) -- (-1.06,-17.863);
			\draw[held] (-0.59,-17.863) -- (-0.59,-18.059);
			\draw[held] (-0.70,-18.059) -- (-0.70,-18.138);
			\draw[held] (-0.70,-18.138) -- (-0.70,-18.648);
			\draw[held] (-0.72,-18.648) -- (-0.72,-18.766);
			\draw[held] (-0.72,-18.766) -- (-0.72,-18.805);
			\draw[held] (-0.72,-18.805) -- (-0.72,-18.923);
			\draw[held] (-0.72,-18.923) -- (-0.72,-19.316);
			\draw[held] (-0.72,-19.316) -- (-0.72,-19.708);
			\draw[held] (-0.79,-19.708) -- (-0.79,-20.297);
			\draw[held] (-0.79,-20.297) -- (-0.79,-20.533);
			\draw[held] (-0.79,-20.533) -- (-0.79,-20.651);
			\draw[held] (-0.79,-20.651) -- (-0.79,-20.847);
			\draw[held] (-0.63,-20.847) -- (-0.63,-22.025);
			\draw[held] (-0.63,-22.025) -- (-0.63,-22.300);
			\draw[limit] (-0.67,-13.78) -- (-0.67,-17.47);
			\draw[blue!73!black,thick] (-0.67,-22.30) ++(0,-0.02) -- ++(0,-0.22);
			\draw[black!50,densely dotted] (P.south) -- (-1.06,-17.47);
			\foreach \x/\y in {
					-4.72/-17.509, 3.28/-17.549, 0.59/-17.588, -3.70/-17.627,
					5.24/-17.666, 4.34/-17.706, 3.27/-17.745, 1.22/-17.784,
					0.83/-17.823, 3.60/-17.902, -3.21/-17.941, -4.70/-17.980,
					4.79/-18.020, -1.93/-18.098, -4.14/-18.177, 2.16/-18.216,
					-2.23/-18.255, 2.77/-18.295, 1.23/-18.334, -3.42/-18.373,
					-4.18/-18.412, 2.86/-18.452, 2.31/-18.491, 4.06/-18.530,
					-2.06/-18.570, -3.66/-18.609, -1.89/-18.687, 4.71/-18.727,
					-1.89/-18.844, 2.49/-18.884, 5.22/-18.962, 2.76/-19.001,
					1.23/-19.041, 0.28/-19.080, 5.29/-19.119, 4.13/-19.159,
					-3.01/-19.198, 5.20/-19.237, -4.59/-19.276, 1.07/-19.355,
					4.60/-19.394, 2.52/-19.433, -1.90/-19.473, -3.62/-19.512,
					1.42/-19.551, 4.66/-19.590, 3.74/-19.630, 0.97/-19.669,
					-2.92/-19.748, 3.63/-19.787, -4.63/-19.826, 4.68/-19.865,
					-3.05/-19.905, 5.30/-19.944, 4.79/-19.983, 2.98/-20.022,
					3.23/-20.062, 0.19/-20.101, 0.83/-20.140, 1.53/-20.180,
					-2.54/-20.219, 1.49/-20.258, 4.60/-20.337, -1.22/-20.376,
					-4.46/-20.415, -4.30/-20.454, 2.02/-20.494, 0.83/-20.572,
					2.10/-20.611, 0.95/-20.690, -3.59/-20.729, 3.10/-20.769,
					0.34/-20.808, -3.89/-20.886, 1.64/-20.926, -2.68/-20.965,
					-0.97/-21.004, -3.31/-21.043, -1.06/-21.083, -2.97/-21.122,
					3.75/-21.161, -3.37/-21.200, 4.06/-21.240, 3.72/-21.279,
					0.31/-21.318, -3.75/-21.358, -3.27/-21.397, -1.19/-21.436,
					2.34/-21.475, 4.86/-21.515, -1.90/-21.554, 1.23/-21.593,
					1.69/-21.632, -1.47/-21.672, -3.74/-21.711, -2.99/-21.750,
					1.81/-21.790, 2.65/-21.829, 4.32/-21.868, 3.01/-21.907,
					0.51/-21.947, -2.62/-21.986, -1.36/-22.064, 3.08/-22.104,
					3.48/-22.143, -3.51/-22.182, 1.41/-22.221, -2.95/-22.261,
					3.59/-22.300}
			\path[rain] (\x,\y) circle (1.1pt);
			\foreach \x/\y in {
					-1.55/-17.863, -0.52/-18.059, -0.92/-18.138, -0.56/-18.648,
					-0.37/-18.766, -1.00/-18.805, -1.23/-18.923, -0.46/-19.316,
					-0.70/-19.708, -0.41/-20.297, -1.14/-20.533, -0.52/-20.651,
					-0.72/-20.847, -0.35/-22.025}
			\path[obs] (\x,\y) circle (1.5pt);
			\draw[black!50] (-4.75,-17.47) -- (5.75,-17.47);
			\draw[black!50] (5.45,-17.47) ++(0,-0.07) -- ++(0,0.14);
			\node[anchor=west,inner sep=2pt] at (5.75,-17.47) {$p_1$};
			\draw[black!50,->] (-4.75,-17.47) -- (-4.75,-22.40);
			\node[rotate=90,inner sep=1pt] at (-5.22,-19.88) {dates $t>T_n$};
			\node[anchor=north,inner sep=1pt,blue!65!black] at (-0.67,-22.60)
			{Prevailing prices $\CSr\subseteq\WS$};
			\node[anchor=north east,black!60,inner sep=1pt] at (6.20,-22.60)
			{Two commodities (schematic)};

			\begin{scope}[shift={(0,-23.88)}]
				\path[obs] (-5.54,0) circle (1.5pt);
				\node[lg] at (-5.10,0) {Retained pair $(\BPr_j,\ZBr_j)$};
				\node[draw,circle,minimum size=0.36cm,inner sep=0pt,font=\scriptsize]
				at (-5.54,-0.59) {};
				\node[lg] at (-5.10,-0.59) {Gale--Nikaid\^o--Debreu estimator};
				\path[rain] (-5.54,-1.18) circle (1.1pt);
				\node[lg] at (-5.10,-1.18)
				{Bourse price not retained, unobserved chatter};
				\draw[fit] (0.72,0) -- (1.22,0);
				\node[lg] at (1.39,0) {Model fitted to $\HHr_n$};
				\draw[fit,fill=white] (0.97,-0.59) circle (4pt);
				\fill (0.97,-0.59) circle (2.4pt);
				\node[lg] at (1.39,-0.59) {Prediction $\predr_{n+1}\in\WSfr_n$};
				\fill[band] (0.72,-1.33) rectangle (1.22,-1.03);
				\draw[held] (0.97,-1.33) -- (0.97,-1.03);
				\node[lg] at (1.39,-1.18)
				{Bourse prices within $\tol_m$ of $\predr_{m+1}$, $m\ge n$};
			\end{scope}
		\end{tikzpicture}%
	}
	\caption{\emph{Self-confirmation at Walras's bourse.}
		From the retained prices and reports alone, our statistician predicts
		$\predr_{n+1}$. Of the prices called out by Walras's criers, the
		groping rule retains the first within $\tol_n$ of the prediction,
		before its report is made. The retained price and its report enter
		the history used for the next prediction. As $\tol_n\to0$, the
		auctioneer's groping drives the prediction error to zero almost
		surely. The two lower panels illustrate the single-valued case of
		Section~\ref{sec:economy}.
		For each report or excess demand vector
		$y$, the first plots $y_1-y_2$ against $p_1$. The second plots the
		bourse prices called out after $T_n$, date by date.}
	\label{fig:model}
\end{figure}

The interpretation, illustrated in Figure~\ref{fig:model}, is that the
prevailing prices are the connected set
of cluster points of the observed prices.
Of the limitations of this interpretation we mention only one.
The groping for equilibrium precedes the conclusion of any
trade \citep[for discussion see][]{mckenzie1960}.

Two additional theorems are proved. Theorem~\ref{thm:adaptive}
replaces the groping rule by \emph{self-confirmation}, a solution concept
familiar in the literature on public prediction and rational expectations.
Theorem~\ref{thm:selection}
generalises the groping rule to an endogenous retention rule that may depend
on the distribution of the data, and we relate it to the institutional
literature on selecting a forecaster. In both theorems
the statistician is unchanged and frequentist invisibility holds.

\subsection{Coin-flip economy: Hayek's changing economy}

The Supreme Economic Council of statisticians proposed by
\citet{dickinson1933} would have to adjust prices in an
economy in which, as \citet[p.~131]{hayek1940} put it,
``constant change is the rule''. Consider the following
stylised example of Hayek's ever-changing economy
(Section~\ref{sec:three-commodities}).

We construct two stable economies whose mean after randomisation
\citep{greenmajumdar1975} exhibits the instability of
\citet{scarf1960}.

There are two economies with the same three commodities.
Each satisfies the aggregate weak axiom and has a unique
equilibrium price to which Samuelson t\^atonnement converges
from every initial price. At each bourse price a fresh toss
of a fair coin determines which economy reports excess demand.
The mean economy has a unique equilibrium price at which
neither economy clears.

On every general study with these reports and under every groping,
the retained prices and our statistician's predictions converge almost
surely to this unique price, although the reporting noise
does not vanish.
Here the equilibrium price of the mean economy happens to be the
only free-disposal equilibrium price common to all economies
consistent with the study.
Our statistician need not know the mean
economy. Our results impose no restrictions on the economies
beyond those of \citet{debreu1959}.
The reports need not arise from a randomisation over economies.
The mean economy of the example has the following properties.

\begin{list}{\roman{enumi}.}{\usecounter{enumi}%
		\settowidth{\labelwidth}{iii.}%
		\setlength{\leftmargin}{\labelwidth}%
		\addtolength{\leftmargin}{\labelsep}%
		\setlength{\itemsep}{0pt}\setlength{\parsep}{0pt}}
	\item The mean economy has a unique equilibrium price.
	      It is regular in the sense that the reduced Jacobian
	      of aggregate excess demand is nonsingular at that
	      price \citep[cf.][]{debreu1970}.
	      Aggregate excess demand violates gross substitutability in every
	      neighbourhood of that price. The classical global
	      stability theorems of \citet{arrowblockhurwicz1959},
	      \citet{mckenzie1960} and \citet{uzawa1960}
	      do not apply.
	\item It violates the local weak axiom of
	      \citet[Theorem~2]{ermolievkeyzernorkin2000}, whose
	      stochastic t\^atonnement is closest to our analysis.
	      They allow for errors in the measurement of excess
	      demand and introduce random price shocks. They prove
	      almost sure convergence of the best recorded prices
	      to the equilibrium set under the assumption that the
	      weak axiom holds in a neighbourhood of some equilibrium
	      price.

	\item It violates the law of demand for every choice of
	      price levels. It therefore admits no Frisch excess
	      demand representation of the kind used by
	      \citet[Proposition~5.4.A]{werninglorenzoni2026}
	      to establish global stability. At its equilibrium
	      price it violates their weaker Hicks condition.\footnote{~%
		      \citet{werninglorenzoni2026} take up Arrow's
		      price-setting programme to study Samuelson's stability
		      problem. They assume perfect foresight of aggregate
		      prices and quantities and condition on marginal
		      utilities of income that remain constant along each
		      equilibrium path. The reciprocals of these marginal
		      utilities play the role of the welfare weights of
		      \citet{negishi1960}. Their benchmark global stability
		      result further requires separability eliminating demand
		      spillovers and sufficiently slow price adjustment relative
		      to discounting. Their Frisch representation implies a
		      law of demand for aggregate excess demand. This inequality
		      does not follow from the assumptions of \mbox{\citet{debreu1959}},
		      even if one also imposes regularity in the sense of
		      \citet{debreu1970}.
	      }
	\item With unit adjustment speeds and prices normalised
	      to $S$, its equilibrium price is a repeller under
	      Samuelson t\^atonnement, and the dynamics admit
	      a periodic orbit. With the third commodity as a
	      fixed num\'eraire, the equilibrium is a repeller
	      for every choice of positive adjustment speeds.
	\item The equilibrium involves trade in every
	      disaggregation of the mean economy. The stability
	      results for no-trade equilibria of
	      \citet{arrowhurwicz1958} and
	      \citet{balasko1975,balasko2007} therefore
	      do not apply.
\end{list}

The claims on this example are verified in
Section~\ref{sec:three-commodities} and
Appendix~\ref{app:coin-economies}.

\subsection{Final remarks}
The study of the invisibility of the invisible hand was
suggested to us by the question of the empirical content of
general equilibrium theory raised by \mbox{\citet{chiappori2026}}
in his presidential address to the \emph{Society for the
	Advancement of Economic Theory}. Conditions under which
characteristics of an economy are determined by the dependence
of equilibrium prices on individual endowments have been
given by \citet{kublerchiapporiekelandpolemarchakis2002}
and \citet{chiapporiekelandkublerpolemarchakis2004}.
The determination of individual characteristics from aggregate
market observations has been studied by
\citet{chiapporisalaniesalaniegandhi2019}.
In these results equilibrium prices are data. At Walras's bourse
they are what our statistician learns.
By frequentist invisibility our statistician
does not learn excess demand at other prices, and the bourse does
not distinguish economies with the same equilibrium prices
(Lemma~\ref{lem:monotone}).
The latter may persist even when the distribution of
the entire bourse is known.
No more than equilibria is learned from observations of the bourse.

An aggregate economy in the sense of \citet{debreu1959} admits the
interpretation that it is formed from a continuum of consumers and
producers \citep{aumann1966,hildenbrand1974}. Any normative conclusion
drawn from invisibility needs to suppose that the aggregate economy
is so formed, that is, that it is the consequence of perfect
competition in the sense of \mbox{\citet{aumann1964}}.

\clearpage

\section{Walras's bourse}
\label{sec:bourse}

There are $\ell\ge2$ \emph{commodities}, indexed by $h=1,2,\ldots,\ell$.
The \emph{commodity space}
is $\R^\ell$ endowed with its Euclidean norm $\norm{\cdot}$
and pointwise ordering. The supremum norm is denoted
$\norm{\cdot}_\infty$, the order unit is $\one=(1,\ldots,1)$
and $e_h$ is the $h$th vector of the standard basis.
The \emph{price space} is the unit simplex
\[
	S=\Bigl\{p\in\R^\ell_+\colon\sum_{h=1}^\ell p_h=1\Bigr\}\,.
\]
Following \citet[Chapter~2]{debreu1959}, we take the finite
number $\ell$ of commodities, each commodity's unit of
measurement and their labelling as fixed.

\emph{Walras's bourse} is a stochastic process
$(P_t,\ZB_t)_{t\ge1}$. At date $t$ the \emph{bourse price} is
$P_t\in S$ and the \emph{reported imbalance}, or \emph{report}, is
$\ZB_t\in\R^\ell$. Each report is integrable.

The \emph{history} at date $t$ is
$\HH_t=(P_s,\ZB_s)_{1\le s\le t}$.
The \emph{interim history} is
$\IH_t=(\HH_{t-1},P_t)$, with $\IH_1=P_1$.
As usual, conditioning and measurability with respect to a history
refer to the sigma-algebra it generates.
The \emph{interim expected report} and the \emph{interim noise} are,
respectively,
\[
	\EZB_t=\E[\ZB_t\mid\IH_t]
	\qquad\text{and}\qquad
	\NZB_t=\ZB_t-\EZB_t\,.
\]

Walras's bourse satisfies \emph{Walras's law in expectation},
\begin{equation}
	P_t\cdot\EZB_t\le 0
	\qquad\text{almost surely for every }t\ge1\,.
	\label{eq:walras}
\end{equation}
It also satisfies the \emph{moment condition} with a finite
constant $\omega$,
\[
	\E\bigl[\norm{\ZB_t}_\infty^{\ell+1}\mid\IH_t\bigr]\le\omega
	\qquad\text{almost surely for every }t\ge1\,.
\]
With $\nu=\ell+1$, $\beta=\omega^{1/\nu}$ and $\kappa=2^\nu\omega$,
the moment condition gives, almost surely,
\begin{equation}
	\norm{\EZB_t}_\infty\le\beta
	\qquad\text{and}\qquad
	\E[\norm{\NZB_t}_\infty^\nu\mid\IH_t]\le\kappa
	\qquad\text{for every }t\ge1\,.
	\label{eq:noise-moment}
\end{equation}
Conversely, these two bounds give the moment condition with
$2^{\nu-1}(\beta^\nu+\kappa)$ in place of $\omega$.

The noise bound allows uniformly bounded noise and conditionally
Gaussian noise with uniformly bounded conditional variances.

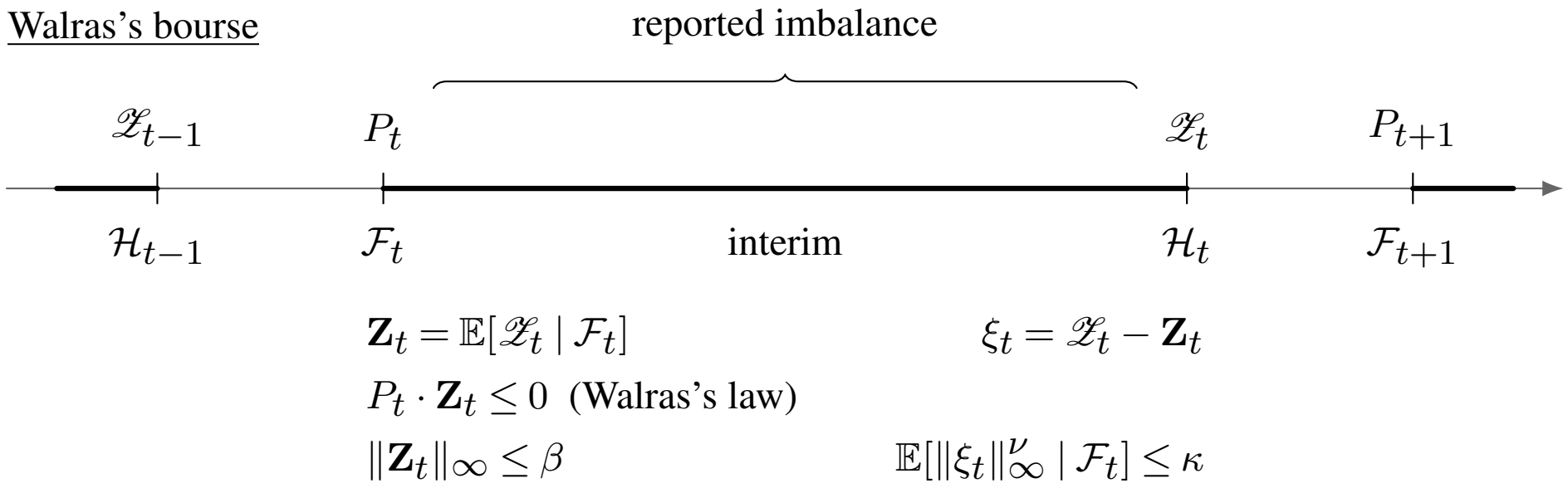
\begin{center}
	\begin{tikzpicture}[>=Latex,line cap=round,font=\footnotesize]
		\draw[->,black!60] (-0.4,0) -- (12.0,0);
		\draw[very thick] (0,0) -- (0.8,0);
		\draw[very thick] (2.6,0) -- (9.0,0);
		\draw[very thick] (10.8,0) -- (11.6,0);
		\foreach \x in {0.8,2.6,9.0,10.8}
		\draw (\x,-0.12) -- (\x,0.12);
		\node[above=5pt] at (0.8,0) {$\ZB_{t-1}$};
		\node[above=5pt] at (2.6,0) {$P_t$};
		\node[above=5pt] at (9.0,0) {$\ZB_t$};
		\node[above=5pt] at (10.8,0) {$P_{t+1}$};
		\node[below=5pt] at (0.8,0) {$\HH_{t-1}$};
		\node[below=5pt] at (2.6,0) {$\IH_t$};
		\node[below=5pt] at (5.8,0) {interim};
		\node[below=5pt] at (9.0,0) {$\HH_t$};
		\node[below=5pt] at (10.8,0) {$\IH_{t+1}$};
		\draw[decorate,decoration={brace,amplitude=3pt}]
		(3.0,0.8) -- (8.6,0.8);
		\node[above=6pt] at (5.8,0.8) {reported imbalance};
		\node[anchor=base west,inner xsep=0pt] at (-0.4,1.2)
		{\underline{Walras's bourse}};
		\node[anchor=base west,inner xsep=0pt] at (2.45,-1.25)
		{$\EZB_t=\E[\ZB_t\mid\IH_t]$};
		\node[anchor=base west,inner xsep=0pt] at (2.45,-1.75)
		{$P_t\cdot\EZB_t\le0$\enspace(Walras's law)};
		\node[anchor=base west,inner xsep=0pt] at (2.45,-2.25)
		{$\norm{\EZB_t}_\infty\le\beta$};
		\node[anchor=base east,inner xsep=0pt] at (9.15,-1.25)
		{$\NZB_t=\ZB_t-\EZB_t$};
		\node[anchor=base east,inner xsep=0pt] at (9.15,-2.25)
		{$\E[\norm{\NZB_t}_\infty^\nu\mid\IH_t]\le\kappa$};
	\end{tikzpicture}
\end{center}

\subsection{Economies consistent with the bourse}

Let $X$ be a nonempty compact subset of $S$. An \emph{economy} on $X$
is an upper hemicontinuous aggregate excess demand correspondence
$\zd\colon X\too\R^\ell$ with nonempty, closed, convex
values, in the sense of \citet{debreu1959}. It satisfies Walras's law,
\[
	p\cdot y\le0
	\qquad\text{for every }p\in X\text{ and every }y\in\zd(p)\,.
\]
We also require that there be a compact set $K\subseteq\R^\ell$
such that $\zd(p)\cap K\ne\varnothing$ for every $p\in X$
\citep[Section~5.7]{debreu1959}.
An economy on $S$ is simply called an economy.

For an economy $\zd$ on $X$, the set of
\emph{free-disposal equilibrium prices} is
\[
	\WW(\zd)=\{p\in X\colon\zd(p)\cap(-\R^\ell_+)\ne\varnothing\}\,.
\]

An economy $\zd$ on $S$ is \emph{consistent} with the bourse if,
almost surely,
\[
	\EZB_t\in\zd(P_t)
	\qquad\text{for all but finitely many }t\,.
\]
Equivalently, almost surely, $\ZB_t\in\zd(P_t)+\NZB_t$ for all but
finitely many $t$.
Consistency is required only in expectation.

\begin{lemma}[Existence of consistent economies]
	\label{com:whole}
	Every bourse admits infinitely many consistent economies $\zd$
	with $\WW(\zd)=S$.
\end{lemma}

Walras's bourse has no single underlying
economy generating its data. The \emph{Walrasian set} of the
bourse consists of the free-disposal equilibrium prices common
to all consistent economies,
\[
	\WS=\bigcap_{\zd\,\text{consistent with the bourse}}\WW(\zd)\,.
\]

\subsection{Sets defined by a price process}

The \emph{price process} $P=(P_t)_{t\ge1}$ of the bourse determines three
sets, the \emph{exploration set} $\ES(P)$, the \emph{study set} $\SP(P)$ and the
\emph{cluster set} $\CS(P)$ by
\[
	\begin{aligned}
		\ES(P)
		 & = \bigl\{p\in S\colon
		\PP\bigl(\norm{P_t-p}<\epsilon
		\text{ for infinitely many }t\bigr)>0
		\quad\text{for every }\epsilon>0\bigr\}\,,             \\[3pt]
		\SP(P)
		 & = \bigl\{p\in S\colon
		\PP\bigl(\norm{P_t-p}<\epsilon
		\text{ for infinitely many }t\bigr)=1
		\quad\text{for every }\epsilon>0\bigr\}\,,             \\[3pt]
		\CS(P)
		 & = \bigcap_{n\ge1}\overline{\{P_t\colon t\ge n\}}\,.
	\end{aligned}
\]
A price $p$ is \emph{not explored} by $P$ if $p\notin\ES(P)$,
that is, if $p$ has a neighbourhood that $P$ almost surely
visits only finitely often. The sets $\ES(P)$ and $\SP(P)$
are deterministic and $\CS(P)$ is a random set.
Almost surely, $\CS(P)$ is nonempty and
\[
	\SP(P)\subseteq\CS(P)\subseteq\ES(P)\,.
\]
When $P$ is understood we simply write $\SP, \CS, \ES$ for the sets.
The cluster set $\CS(x)$ of any other sequence $x$ in $S$ is defined
in the same way.

A bourse is a \emph{general study}, or simply a \emph{study},
if every price is studied, that is, if $\SP(P)=S$.
In that case, almost surely, all three sets coincide with $S$.

\subsection{The bourse economy}

Define the correspondence
$\mzb\colon\ES\too\R^\ell$ by
\[
	\mzb(p)
	=\bigcap_{\zd\,\text{consistent with the bourse}}\zd(p)
	\qquad\text{for every }p\in\ES\,.
\]
Following \citet{yannelisprabhakar1983}, we say that each consistent
economy $\zd$ \emph{majorises} $\mzb$ on $\ES$, because
$\mzb(p)\subseteq\zd(p)$ for every $p\in\ES$.

\begin{lemma}
	\label{lem:bourse}
	For every bourse, the exploration set $\ES$ is nonempty
	and compact, and $\mzb$ is an economy on $\ES$.
\end{lemma}

A consistent economy is defined on $S$ and may have free-disposal
equilibrium prices outside $\ES$, the domain of $\mzb$.

The central property of all bourses is that $\WS\subseteq\ES$.
A price not explored is not in the Walrasian set.
\begin{proposition}[The Walrasian set]
	\label{lem:construct}
	For every bourse, the Walrasian set $\WS$ is compact and
	\[
		\WW(\mzb)=\WS\subseteq\ES\,.
	\]
	The set $\WS$ may be empty.
\end{proposition}

We call $\mzb$ the \emph{bourse economy}.

Finally, we consider the special case in which an aggregate economy
consistent with the bourse is single-valued.

\begin{lemma}[Single-valued consistent economy]
	\label{com:single}
	If $\zd$ is a single-valued economy consistent with the bourse,
	then $\mzb=\zd|_{\ES}$ and
	$\WS=\WW(\zd)\cap\ES$.
\end{lemma}

\section{Our statistician}
\label{sec:predictor}

The statistician fits a model to the bourse
history $\HH_t$. At every date $t$ the model is computed
again from the past observations alone, those of dates
$1,\ldots,t$, and it gives the prediction for date $t+1$.
Fix a \emph{smoothing constant} $\gamma>0$.
For every $p\in S$, put
\[
	\mathcal R_p=\bigl\{\norm{p-P_i}^2\colon i\le t\bigr\}\,.
\]
Put
\[
	r_p=\max\argmin_{r\in\mathcal R_p}
	\left\{
	r+\frac{\gamma}
	{\#\{i\le t\colon\norm{p-P_i}^2\le r\}}
	\right\}\,.
\]
The choice of the squared radius $r_p$ weighs closeness to $p$
against the number of observations within the radius. A larger
$\gamma$ favours more observations. The date $t\ge1$ is fixed;
we suppress, in the notation, the dependence of $\mathcal R_p$
and $r_p$ on $t$.

The \emph{local mean} is
\[
	\LZB_t(p)=\frac{1}{\#\{i\le t\colon\norm{p-P_i}^2\le r_p\}}
	\sum_{i\le t\colon\norm{p-P_i}^2\le r_p}\ZB_i\,.
\]
The \emph{fitted model}, or \emph{estimator}, is the correspondence
$\mzbf_t\colon S\too\R^\ell$ defined by
\[
	\mzbf_t(p)
	=\conv\Bigl\{
	\LZB_t(P_i)
	-\bigl(p\cdot\LZB_t(P_i)\bigr)\one\colon
	i\le t,\ \norm{p-P_i}^2=\min\mathcal R_p
	\Bigr\}\,.
\]
At a price $p$, the fitted model consists of the local means at the
observed prices nearest to $p$, each shifted by the same amount in
every market so that Walras's law holds with equality at $p$, and of
their convex combinations.
For related estimators of conditional expectations, see
\citet{devroyegyorfikrzyzaklugosi1994}.

The fitted model has a compact graph and nonempty convex values and
satisfies Walras's law with equality (Lemma~\ref{lem:predictor1}).
It is thus a Gale--Nikaid\^o--Debreu excess demand correspondence,%
\footnote{~\citealp[See][]{gale1955,nikaido1956,debreu1956}.}
an economy.

For every $t\ge1$, let
\[
	\WSf_t=\WW(\mzbf_t)\,.
\]
For every history of length $t\ge1$, this set is nonempty
and compact (Lemma~\ref{lem:predictor}).

The \emph{prediction} $\hat p_{t+1}\in S$ satisfies
\begin{equation}
	\hat p_{t+1}\in
	\argmin_{p\in\WSf_t}
	\min_{1\le i\le t}\norm{p-P_i}^2\,.
	\label{eq:rule}
\end{equation}
The rule selects a free-disposal equilibrium nearest to an
observed price. If $\WSf_t$ contains observed prices,
then the prediction is the one among them whose first appearance
in the history is latest. Any remaining tie is resolved by
successively minimising squared distance to the vertices of
$S$ in their fixed order.
If $\HH_t$ has a density with respect to relative Lebesgue measure
on $(S\times\R^\ell)^t$,
then the minimiser in \eqref{eq:rule} is almost surely unique,
so neither tie rule is needed (Lemma~\ref{lem:position}).
The prediction can be computed exactly by finitely many
arithmetic operations and comparisons
(Lemma~\ref{lem:computation}).

\section{Learning}
\label{sec:studies}

As mentioned in the Introduction, Walras's auctioneer has two
parts, our statistician and a groping.
A \emph{groping} is a pair $(T_1,(\gtol_n)_{n\ge1})$,
where $T_1\ge1$ is a deterministic \emph{starting date} and,
for every $n\ge1$,
\[
	\gtol_n\colon(S\times\R^\ell)^n\to\R_{++}
\]
is a Borel function. We require that
\[
	\gtol_n\bigl((p_t,y_t)_{t=1}^n\bigr)\longrightarrow0
	\qquad\text{for every }(p_t,y_t)_{t\ge1}
	\in(S\times\R^\ell)^{\mathbb N}\,.
\]
A groping is distribution-free. For any starting date, any
deterministic sequence of positive numbers converging to zero
gives a groping with each $\gtol_n$ constant.

Given a groping, we define the \emph{observations} of our
statistician at any bourse recursively. The first pair retained
and observed is $(P_{T_1},\ZB_{T_1})$. Suppose that the first
$n$ observations are $(P_{T_j},\ZB_{T_j})_{j=1}^n$.
From these observations the statistician computes the prediction
$\predr_{n+1}$ and the groping gives the \emph{tolerance}
\[
	\tol_n=\gtol_n\bigl((P_{T_j},\ZB_{T_j})_{j=1}^n\bigr)\,.
\]
Let
\[
	T_{n+1}=\inf\{t>T_n\colon\norm{P_t-\predr_{n+1}}<\tol_n\}\,.
\]
If $T_{n+1}<\infty$, then the pair $(P_{T_{n+1}},\ZB_{T_{n+1}})$
is retained and observed. Otherwise there are no further
observations.

The \emph{retained process} is the finite or infinite sequence
of observations
\[
	(\BPr_n,\ZBr_n)=(P_{T_n},\ZB_{T_n})
	\qquad\text{for every }n\text{ such that }T_n<\infty\,.
\]
If almost surely all $T_n$ are finite, then we call the retained
process the \emph{retained bourse}. Its price and prediction
processes are $\BPr=(\BPr_n)_{n\ge1}$ and
$\predr=(\predr_n)_{n\ge2}$.
Write $\CSr=\CS(\BPr)$ and $\ESr=\ES(\BPr)$,
and let $\WSr$ be its Walrasian set.

\begin{lemma}[Existence of a bourse with $\SP=S$]
	\label{exa:studies}
	For every economy $\zd$ on $S$ there is a bourse with $\SP=S$
	such that $\zd$ is consistent with it and with every bourse
	retained from it.
\end{lemma}

We prove the following theorem.

\begin{theorem}[Invisible Hand]
	\label{thm:hand}
	For any groping and any general study, the retained process
	is almost surely infinite and is itself a bourse.
	Almost surely, the cluster set $\CSr$ is connected and
	\[
		\varnothing\ne\CS(\predr)=\CSr\subseteq\ESr=\WSr
		\subseteq\WS\,.
	\]

	If $\WSr$ is totally disconnected, then, almost surely,
	\[
		\lim_{n\to\infty}\BPr_n
		=\lim_{n\to\infty}\predr_n=q\,,
	\]
	where $q$ is a random price whose distribution has
	support $\WSr$.

	The predictions $\hat p_t$ based on the full history
	$\HH_{t-1}$ of the study satisfy
	\[
		\dist(\hat p_t,\WS)\longrightarrow0
		\qquad\text{almost surely}\,.
	\]

	Every economy is consistent with some study
	and with every bourse retained from that study. Every bourse,
	in turn, admits infinitely many consistent economies.
\end{theorem}

\subsection{Self-confirming bourse}

Our solution concept for a bourse is \emph{self-confirmation}.%
\footnote{~\citealp[Compare][]{grunbergmodigliani1954,%
		muth1961,fudenberglevine1993,kalailehrer1993,fostervohra1997,%
		lucas1986,sargent1993,evanshonkapohja2001,kurz1994}.}
For any bourse $(P,\ZB)$, let $\hat p=(\hat p_t)_{t\ge2}$ be
the sequence of predictions of our statistician, each $\hat p_t$
based on the history $\HH_{t-1}$. The bourse is
\emph{self-confirming} if
\begin{equation*}
	\norm{P_t-\hat p_t}\longrightarrow0
	\qquad\text{almost surely}\,.
	\tag{Self-confirmation}
\end{equation*}

\begin{theorem}[A limit theorem for self-confirming bourses]
	\label{thm:adaptive}
	For every self-confirming bourse $(P,\ZB)$,
	\[
		\WS=\ES(P) \quad\text{and}\quad \PP\!\left(
		\varnothing\ne\CS(\hat p)=\CS(P)\subseteq\WS
		\ \text{and}\ \CS(P)\text{ is connected}
		\right)=1\,.
	\]
\end{theorem}

Economies with finitely many equilibrium prices are extensively
studied.\footnote{~\citealp[See][]{debreu1970,%
		dierkerdierker1972,kehoe1991,castrogothen2025}.}
A sufficiently small price floor accommodates the usual boundary
condition in our model.\footnote{~The excess demand function $\zdd$ of
	\citet{debreu1970} is continuous at all strictly positive prices,
	satisfies Walras's law with equality, and obeys the boundary condition
	\[
		\one\cdot\zdd(p_n)\longrightarrow+\infty
		\qquad\text{if }p_n\to p\text{ and }\min_h p_h=0\,.
	\]
	Choose $\delta>0$ small enough that $\one\cdot\zdd(q)>0$ whenever
	$0<\min_h q_h\le\delta$. All zeros of $\zdd$ lie in
	$S_\delta=\{p\in S\colon\min_h p_h\ge\delta\}$. Let $\eta$ be the central
	retraction of $S$ onto $S_\delta$ towards the barycentre and put
	$\zd(p)=\zdd(\eta(p))$. On $S_\delta$, $\zd$ agrees with $\zdd$, and
	strict positivity of prices makes every free-disposal equilibrium a
	zero. Outside $S_\delta$, $p\cdot\zd(p)$ is a negative multiple of
	$\one\cdot\zd(p)>0$. Thus $\zd$ satisfies Walras's law on $S$, and
	its free-disposal equilibrium prices are precisely the zeros of $\zdd$.}
The following lemma gives the learning interpretation of
Theorem~\ref{thm:adaptive} for totally disconnected Walrasian sets.

\begin{lemma}[Finite and totally disconnected Walrasian sets]
	\label{com:disconnected}
	If an economy $\zd$ is consistent with the bourse, then
	$\WS$ is finite (respectively, totally disconnected)
	whenever $\WW(\zd)$ is.\nopagebreak

	Suppose the bourse is self-confirming.
	If $\WS$ is totally disconnected, then
	\[
		\lim_{t\to\infty}P_t
		=\lim_{t\to\infty}\hat p_t=q
		\qquad\text{almost surely}\,,
	\]
	where $q$ is a random price whose distribution has
	support $\WS$.
	In particular, if $\WS$ is finite, then every $p\in\WS$
	has positive probability of being the common limit.
\end{lemma}

Under self-confirmation, $\WS=\ES(P)$ and, almost surely,
prices and predictions have the same nonempty connected cluster
set $\CS(P)\subseteq\WS$. The prices explored by the bourse
are precisely its Walrasian prices. A price lies outside the
Walrasian set if and only if it has a neighbourhood that the
bourse prices almost surely visit only finitely often.

The Walrasian set may be empty
(Proposition~\ref{lem:construct}), in which case the
bourse cannot be self-confirming
(Theorem~\ref{thm:adaptive}).
Even without self-confirmation, almost surely every common
cluster point of the bourse prices and the predictions belongs
to $\WS$ (Lemma~\ref{lem:learning}).

\subsection{Endogenous retention rule}

Theorem~\ref{thm:selection} constructs a self-confirming bourse
by retaining data from a general study. We allow the
tolerance to depend on the entire history of the study up to
the last retained date and require convergence to zero only
almost surely. The construction allows periods of exploration
and selection in an active forecasting environment.
Our institutional interpretation follows
\citet{defariasmegiddo2006}. The bourse selects a forecaster to
follow, and forecast performance depends on the bourse's actions
\citep[see also][]{gibbs2017,willems2017}.
The study explores prices, and eventually our statistician is
the forecaster selected.
Together, Theorems~\ref{thm:adaptive} and~\ref{thm:selection}
generalise the Invisible Hand theorem (Theorem~\ref{thm:hand})
to this wider class of retention rules.

\begin{theorem}[Self-confirming institution]
	\label{thm:selection}
	Let $(P,\ZB)$ be a general study with Walrasian set $\WS$.
	Let $T_1\ge1$ be a deterministic starting date and let
	$(\tol_n)_{n\ge1}$ be a sequence of positive random variables
	converging almost surely to zero. Inductively, for $n\ge1$,
	suppose that $\tol_n$ is a Borel function of $\HH_{T_n}$
	and let
	\[
		T_{n+1}=\inf\{t>T_n\colon\norm{P_t-\predr_{n+1}}<\tol_n\}\,,
	\]
	where $\predr_{n+1}$ is the prediction from the retained
	observations $(P_{T_j},\ZB_{T_j})_{j=1}^n$.

	Almost surely, all $T_n$ are finite. The retained process
	\[
		(\BPr_n,\ZBr_n)_{n\ge1}=(P_{T_n},\ZB_{T_n})_{n\ge1}
	\]
	is a self-confirming bourse and its Walrasian set $\WSr$
	satisfies $\WSr\subseteq\WS$.
\end{theorem}

Suppose now that our statistician observes the bourse price
and the report at every date.

\begin{lemma}[Learning from the full history of a study]
	\label{lem:study-learning}
	For every study $(P,\ZB)$, the predictions $\hat p_t$
	based on the full history $\HH_{t-1}$ satisfy
	\[
		\dist(\hat p_t,\WS)\longrightarrow0
		\qquad\text{almost surely}\,.
	\]
\end{lemma}

Thus learning is possible without groping or self-confirmation.
The predictions approach the Walrasian set, while the observed
bourse prices continue to explore the entire price space $S$.
Almost surely, they visit every neighbourhood of every price
infinitely often and hence never converge.

\subsection{Exact oracle tracking}

The following lemma gives an idealised example of the selection
procedure of Theorem~\ref{thm:selection}.

\begin{lemma}[Exact oracle tracking]
	\label{exa:tracking}
	For every economy $\zd$ on $S$ and every $p_1\in S$,
	there is a deterministic bourse consistent with $\zd$
	such that $P_1=p_1$ and
	\[
		P_{t+1}=\hat p_{t+1}
		\qquad\text{and}\qquad
		\ZB_t\in\zd(P_t)
		\qquad\text{for every }t\ge1\,.
	\]
	This bourse is self-confirming.
\end{lemma}

Theorem~\ref{thm:selection} allows the tolerances to converge
to zero arbitrarily rapidly but gives no bound on the waiting
time. Each prediction is held fixed until a bourse price within
the prescribed tolerance is quoted. In the idealised example,
each prediction becomes the next bourse price and an oracle
supplies an excess demand at that price. Self-confirmation is
the asymptotic counterpart of exact tracking.

Our statistician's prediction rule thus gives a deterministic
price adjustment process applicable to every economy. From any
initial price, the cluster set of prices is nonempty, connected
and consists of free-disposal equilibrium prices of the economy
(Theorem~\ref{thm:adaptive}).\footnote{~Samuelson's
	price adjustment dynamic extends to every economy
	as a differential inclusion on $S$, which has a solution from
	any initial price \citep{cornet1983a}. The cluster points of
	a solution need not be free-disposal equilibrium prices.}

The availability of an oracle is a strong informational
assumption on the economy. It is common to the combinatorial
methods of \citet{scarf1967,scarf1973} and
\citet{eaves1971} and the price adjustment processes of
\citet{smale1976}, \citet{vanderlaantalman1987},
\citet{kamiya1990}, and \citet{herings1997,herings2002}
surveyed by \citet{herings2024}.
Smale's global Newton method requires, in addition, the
price Jacobian of aggregate excess demand.
\citet{saarisimon1978} establish the extent to which
this additional information is indispensable for the
smooth price mechanisms they study.

Even the possibility of obtaining a single noisy report
at a price of one's choice, as in the stochastic approximation
method of \citet{robbinsmonro1951}, is a strong assumption.
Stochastic root-finding also allows repeated simulation at
a chosen argument \citep{pasupathykim2011}. Neither facility
is required in Theorem~\ref{thm:selection}.

As \citet[p.~519]{hayek1945} put it, ``the `data' from
which the economic calculus starts are never for the whole
society `given' to a single mind''.

\subsection{Economically meaningful prices}

In the private ownership economies of
\citet[Section~5.7 and p.~87]{debreu1959}, nonsatiation implies
that every commodity in excess supply at a free-disposal equilibrium
has price zero. For $p\in S$ and $y\le0$, this condition is equivalent
to $p\cdot y=0$. We call
\[
	\WSo
	=\bigl\{p\in\ES\colon
	\text{there exists }y\in\mzb(p)
	\text{ with }y\le0\text{ and }p\cdot y=0\bigr\}
\]
the \emph{economically meaningful part} of $\WS$.

\begin{lemma}[Economically meaningful prices]
	\label{com:meaningful}
	Almost surely, every price $q$ that is a cluster point of both
	prices and predictions belongs to $\WSo$ unless
	$\mzb(q)$ contains a vector strictly negative in every
	coordinate. If $P_t\cdot\EZB_t=0$ almost surely for every $t\ge1$,
	then $\WSo=\WS$ and, almost surely, every such
	cluster point belongs to this set.
\end{lemma}

\subsection{The reachable set of a study}

Fix a study with Walrasian set $\WS$. Let $\Psi$ be the set of
all retention rules of Theorem~\ref{thm:selection}. Each rule
$\psi\in\Psi$ consists of a starting date and an admissible
sequence of tolerances converging almost surely to zero.
It determines the distribution of the retained bourse and
hence its Walrasian set $\WSr_\psi$. We call
\[
	\bigcup_{\psi\in\Psi}\WSr_\psi
\]
the \emph{reachable set} of the study.

For every $\psi\in\Psi$, the retained bourse is self-confirming
and $\WSr_\psi\subseteq\WS$ (Theorem~\ref{thm:selection}).
Thus every reachable price is Walrasian. A price is reachable
if and only if it is explored by the retained bourse under
some rule in $\Psi$ (Theorem~\ref{thm:adaptive}).

Fix $\psi\in\Psi$. Almost surely, the observed prices and the
predictions have the same nonempty connected cluster set
contained in $\WSr_\psi$ (Theorem~\ref{thm:adaptive}).
If $\WSr_\psi$ is totally disconnected, then the two sequences
converge almost surely to a common price in $\WSr_\psi$.
If $\WSr_\psi$ is finite, then every $p\in\WSr_\psi$ has positive
probability of being their common limit
(Lemma~\ref{com:disconnected}).

In particular, if $\WW(\zd)$ is finite for some economy $\zd$
consistent with the study, then a price is reachable if and only if
there is a rule $\psi\in\Psi$ under which the observed prices
and the predictions converge to that price with positive
probability.\footnote{~The following examples arise with three
	commodities. The Walrasian set and the reachable set of a
	study with noisy reports may coincide and consist of a single
	price. The Walrasian set may be a line segment, with or without
	an additional isolated price, and the reachable set may consist
	of the two endpoints of the segment. A study may have two
	Walrasian prices, or every price may be Walrasian, with only
	one price reachable in either case. If retention is allowed
	to depend on the current report, then the predictions may converge
	to a price outside the reachable set. In a self-confirming
	bourse with two Walrasian prices, a fair coin may determine
	which is the limit. A change in the
	unit of measurement of a commodity may alter both the
	prediction and the selection. An economy consistent with a
	study need not be consistent with every bourse retained
	from it.}
In the terminology of planning procedures
\citep{cornet1983b,cornet2024}, the rules of $\Psi$ need not be
neutral, that is, a Walrasian price of the study may be
unreachable.

\section{Disaggregation and empirical invisibility}
\label{sec:economy}

We specialise this section to excess demand functions and take up
the model of \citet{wong1997}.
Here an \emph{economy} is a continuous excess demand function
$\zd\colon S\to\R^\ell$ that satisfies Walras's law
with equality. Consistency is a notion for the aggregate economy.
We introduce its disaggregated counterpart, a rationalisation of the
bourse.

A function $D\colon S\to\R^\ell$ is a \emph{consumer excess demand
	function} if there is a consumer $(\succeq,\omega)$ with strictly
convex, insatiable and continuous preferences $\succeq$ on
$\R^\ell_+$ and an initial endowment $\omega\gg0$ such that, for
every $p\in S$, the vector $x=D(p)+\omega$ lies in $\R^\ell_+$ and
satisfies
\[
	p\cdot x\le p\cdot\omega\qquad\text{and}\qquad x\succeq y
	\qquad\text{whenever }y\in\R^\ell_+\text{ and }
	p\cdot y\le p\cdot\omega\,.
\]
A tuple of consumer excess demand functions $(D_1,\ldots,D_N)$ is a
\emph{disaggregation} of the economy $\zd$ if
\[
	\zd(p)=\sum_{i=1}^ND_i(p)
	\qquad\text{for every }p\in S\,.
\]
We present the ``anything goes'' theorem in the form of
\citet{wong1997}, which holds at every price in $S$.

\begin{theorem*}[Debreu--Sonnenschein--Mantel]
	Every economy admits a disaggregation.
\end{theorem*}

A \emph{rationalisation} of the bourse by the economy $\zd$ consists
of a disaggregation $(D_1,\ldots,D_N)$ of $\zd$ and a continuous
\emph{inclusion probability function} $\alpha\colon S\to[0,1]^N$
such that, almost surely,
\[
	\EZB_t=\sum_{i=1}^N\alpha_i(P_t)D_i(P_t)
	\qquad\text{for every }t\ge1\,.
\]
We interpret $\alpha_i(p)$ as the probability that consumer $i$
is assigned to the bourse at the price $p$. The \emph{expected
	excess demand function} of the consumers assigned to the bourse is
\[
	\mg(p)=\sum_{i=1}^N\alpha_i(p)D_i(p)
	\qquad\text{for every }p\in S\,.
\]
It is an economy, and it is consistent with the bourse. If every
consumer is assigned with probability one, then $\mg=\zd$ and the
economy itself is consistent with the bourse. Rationalisation is a
restriction on interim expected reports. The assignment interpretation
explains these expectations; it does not require all reporting noise to
be generated by random inclusion of consumers.

Walras's bourse belongs to the class $\mathcal B(\zd)$ if it admits a
rationalisation by $\zd$ that satisfies $\WW(\mg)\subseteq\WW(\zd)$.
In that case it satisfies \eqref{eq:walras} with equality, because
$\mg$ is an economy.
By Lemma~\ref{com:single}, $\mzb=\mg$ on $\ES$ and
$\WS=\WW(\mg)\cap\ES\subseteq\WW(\zd)$. Every
price in the Walrasian set is a free-disposal equilibrium of the
economy.

\begin{lemma}[Invisibility]
	\label{lem:monotone}
	For every two economies $\zd$ and $\zds$, we have
	\[
		\WW(\zd)\subseteq\WW(\zds)
		\qquad\text{if and only if}\qquad
		\mathcal B(\zd)\subseteq\mathcal B(\zds)\,.
	\]
\end{lemma}

The interpretation of this result as invisibility assumes that
only the bourse is observed and that no further information about
its rationalisation is available. The ambiguity lies in the
disaggregation.

We interpret the requirement $\WW(\mg)\subseteq\WW(\zd)$ in the
definition of $\mathcal B(\zd)$ as a condition of balance on the
assignment of consumers to the bourse. In expectation, if at a price
the group assigned to the bourse has excess supply, then the group
not assigned has excess demand no greater than that excess supply.
That is, at every price $p\in S$,
\[
	\sum_{i=1}^N\alpha_i(p)D_i(p)\le0
	\quad\text{implies}\quad
	\sum_{i=1}^N\bigl(1-\alpha_i(p)\bigr)D_i(p)
	\le-\sum_{i=1}^N\alpha_i(p)D_i(p)\,.
\]
A rationalisation allows unequal inclusion probabilities that take the
characteristics of the consumers into account.
We give a stratified sampling example in which the condition for
balance can be stated directly in terms of the two stratum totals.

There are $N=6k$ individuals in the economy, where $k\ge1$
is an integer. Each individual is a sampling unit. The
population is partitioned into two strata, $A$ and $B$,
each containing $3k$ individuals.
For $x\in\{A,B\}$ and $i=1,\ldots,3k$, let
$D_{ix}\colon S\to\R^\ell$ denote the excess demand
function of individual $i$ in stratum $x$.
The aggregate excess demand function is
\[
	\zd(p)=\sum_{i=1}^{3k}D_{iA}(p)
	+\sum_{i=1}^{3k}D_{iB}(p)
	\qquad \text{for every }p\in S\,.
\]

The inclusion probability of individual $i$ in stratum $x$ is
\[
	\alpha_{ix}=
	\begin{cases}
		\tfrac13, & \text{if }x=A\,, \\[2pt]
		\tfrac23, & \text{if }x=B\,.
	\end{cases}
\]
Assume that the partition satisfies the following balance
condition. For every $p\in S$,
\[
	\sum_{i=1}^{3k}D_{iA}(p)
	+2\sum_{i=1}^{3k}D_{iB}(p)\le0
	\quad\text{implies}\quad
	\zd(p)\le0\,.
\]

The expected aggregate excess demand of the individuals at the bourse is
\[
	\mg(p)=\frac13\sum_{i=1}^{3k}D_{iA}(p)
	+\frac23\sum_{i=1}^{3k}D_{iB}(p)\,.
\]
The expected aggregate excess demand of the individuals not at the bourse is
\[
	\zd(p)-\mg(p)=\frac23\sum_{i=1}^{3k}D_{iA}(p)
	+\frac13\sum_{i=1}^{3k}D_{iB}(p)\,.
\]

Knowing $\mg$ determines $\WW(\mg)$, and the balance condition
guarantees that every price in $\WW(\mg)$ is an equilibrium of the
whole economy.

\section{A coin-flip example with three commodities}
\label{sec:three-commodities}

There are three commodities and two economies, $\zdc{-}$ and
$\zdc{+}$. Put
\[
	b=\tfrac13\one,\qquad d=\tfrac1{10}(1,-1,0),\qquad
	A=\begin{pmatrix}0&1&-1\\-1&0&1\\1&-1&0\end{pmatrix}\,,
\]
and define, for every $p\in S$,
\[
	h_0(p)=\tfrac34Ap-p+\norm p^2\one,
	\qquad h_d(p)=d-(p\cdot d)\one\,.
\]
Let $\rho\colon S\to(-1,1)$ be given by
\[
	\rho(p)=\tanh\bigl(\tfrac{45}{4}(p_1-p_2)\bigr)\,.
\]
The two excess demand functions are
\[
	\zdc{\pm}(p)=(1\pm\rho(p))\bigl(h_0(p)\pm h_d(p)\bigr)\,.
\]

Both economies satisfy the aggregate weak axiom.
Skew-symmetry of $A$ gives, for every $p,q\in S$,
\[
	\frac{p\cdot\zdc{\pm}(q)}{1\pm\rho(q)}
	+\frac{q\cdot\zdc{\pm}(p)}{1\pm\rho(p)}
	=\norm{p-q}^2\,.
\]
Because both denominators are positive, $p\ne q$ and
$p\cdot\zdc{\pm}(q)\le0$ imply $q\cdot\zdc{\pm}(p)>0$.

Each economy has a unique equilibrium price,
\[
	p^\pm=b\pm\frac1{215}(2,-14,12)\,.
\]
Direct substitution gives $\zdc{\pm}(p^\pm)=0$, and
uniqueness follows from the aggregate weak axiom.
In each economy, prices under normalised Samuelson
t\^atonnement with unit adjustment speeds converge to
its equilibrium from every initial price in $S$.

At each date $t$, after the bourse price $P_t$ is called out,
a fair coin $C_t\in\{-,+\}$ is tossed independently of
the interim history. The reported imbalance is
\[
	\ZB_t=\zdc{C_t}(P_t)\,.
\]
Thus $\E[\ZB_t\mid\IH_t]=\mg(P_t)$, where
\[
	\mg(p)=\tfrac12\bigl(\zdc{-}(p)+\zdc{+}(p)\bigr)
	=h_0(p)+\rho(p)h_d(p)\,.
\]
The mean economy has the unique equilibrium price
\[
	b=\tfrac12(p^-+p^+)\,.
\]
Neither component economy clears at this price, because
$\zdc{\pm}(b)=\pm d$.

Under Samuelson t\^atonnement with unit adjustment speeds
and prices normalised to $S$, the dynamics are
\[
	\dot p=\mg(p)-p\bigl(\one\cdot\mg(p)\bigr)\,.
\]
The eigenvalues of the linearisation at $b$ are
$\tfrac18\pm\tfrac{3\sqrt3}{8}i$. Thus $b$ is a repeller.
The dynamics also admit a periodic orbit
(Appendix~\ref{app:coin-economies}), giving a cycling
benchmark in the spirit of \mbox{\citet{scarf1960}}.

For Samuelson t\^atonnement with the third commodity as
a fixed num\'eraire, let $\pi\in\R_{++}^3$, hold
$\pi_3=1/3$, and fix adjustment speeds $\phi_1,\phi_2>0$.
The remaining prices satisfy
\[
	\dot\pi_h
	=\phi_h\bigl(\mg(\pi/(\one\cdot\pi))\bigr)_h
	\qquad\text{for }h=1,2\,.
\]
This is a different adjustment rule from the normalised
flow above. At $\pi=b$, the Jacobian of the first two
excess demands with respect to $(\pi_1,\pi_2)$ is
\[
	\frac1{24}
	\begin{pmatrix}
		11  & -1 \\
		-37 & 11
	\end{pmatrix}\,.
\]
Its determinant is $7/48$, so $b$ is a regular equilibrium
price. The derivative of the second excess demand with
respect to the first price is $-37/24$. Gross
substitutability fails in every neighbourhood of $b$.
The Jacobian of the dynamics is obtained by multiplying
the rows by $\phi_1$ and $\phi_2$. Its trace
$\tfrac{11}{24}(\phi_1+\phi_2)$ and determinant
$\tfrac7{48}\phi_1\phi_2$ are positive. Both
eigenvalues have strictly positive real part, and $b$
is a repeller for every choice of positive adjustment
speeds.

Put $v=(1,-1,0)$ and $p_s=b+sv$. Differentiation at $b$
gives
\[
	D\mg(b)v
	=\tfrac34Av-v+\tfrac{45}{2}d
	=\bigl(\tfrac12,-2,\tfrac32\bigr)\,.
\]
Because $\mg(b)=0$ and $p_s\cdot\mg(p_s)=0$,
\begin{equation}
	b\cdot\mg(p_s)
	=-s\,v\cdot\mg(p_s)
	=-\tfrac52s^2+o(s^2)<0
	\label{eq:coin}
\end{equation}
for all sufficiently small nonzero $s$.

The aggregate weak axiom would require
$b\cdot\mg(p_s)>0$, because $p_s\cdot\mg(b)=0$ and
$p_s\ne b$. By \eqref{eq:coin}, it fails in every
neighbourhood of $b$. Because $b$ is the unique equilibrium,
the local weak axiom required by
\citet[Theorem~2]{ermolievkeyzernorkin2000} is not
satisfied.

The equilibrium at $b$ involves trade in every
disaggregation $(D_1,\ldots,D_N)$ of $\mg$.
Suppose, to the contrary, that $D_i(b)=0$ for every $i$.
Each consumer's endowment is affordable at every price
and, by strict convexity of preferences, is uniquely
demanded at $b$. A bundle demanded at another price is
weakly preferred to the endowment and, if distinct,
must therefore be unaffordable at $b$. Hence
$b\cdot D_i(p)\ge0$ for every $i$ and every $p\in S$.
Summing at $p_s$ gives $b\cdot\mg(p_s)\ge0$, contrary
to \eqref{eq:coin}. The stability results for no-trade
equilibria of \citet{balasko1975,balasko2007} therefore
do not apply.

Inequality \eqref{eq:coin} also excludes the Frisch excess
demand representation underlying the global stability
result of \citet{werninglorenzoni2026}
for exchange economies without demand spillovers.
Under their separability assumption, effective and
notional excess demands coincide. With marginal
utilities of income fixed, such a representation has
the form
\[
	F(p)\in\argmax_{y\in Y}\bigl\{u(y)-p\cdot y\bigr\}\,,
\]
where the utility function $u$ and feasible set $Y$ are
independent of prices. Adding the optimality inequalities
at two prices $p$ and $q$ gives the law of demand:
\[
	(p-q)\cdot\bigl(F(p)-F(q)\bigr)\le0\,.
\]
For the mean economy, however, every $\lambda,\mu>0$
and every sufficiently small nonzero $s$ satisfy
\[
	(\lambda p_s-\mu b)\cdot
	\bigl(\mg(p_s)-\mg(b)\bigr)
	=-\mu b\cdot\mg(p_s)>0\,.
\]
Thus no positive rescaling of these two price vectors
restores the law of demand.

The weaker Hicks condition of
\citet{werninglorenzoni2026}
also fails for every differentiable extension of $\mg$
to a neighbourhood of $b$ in $\R^3$. Let $B$ be the
Jacobian of such an extension at $b$. Because $v$ is
tangent to $S$, we have $Bv=D\mg(b)v$ and therefore
\[
	\bigl(v_h(Bv)_h\bigr)_{h=1}^3
	=\bigl(\tfrac12,2,0\bigr)\,.
\]
For each $h$ with $v_h\ne0$, the product
$v_h(Bv)_h$ is strictly positive, contrary to the
Hicks condition.

\subsection{Groping with coin-flip reports}

Suppose that the bourse is a study.
For example, after an arbitrary initial bourse price, draw
prices independently and uniformly on $S$, independently
of the coin tosses. Every realised report satisfies
Walras's law with equality and $\norm{\ZB_t}_\infty<4$.
Because $\mg$ is consistent with the study,
Lemma~\ref{com:single} gives
\[
	\WS=\WW(\mg)=\{b\}\,.
\]
For every groping, Theorem~\ref{thm:hand} therefore gives
\[
	\WSr=\ESr=\{b\},\qquad
	\BPr_n\longrightarrow b,\qquad
	\predr_n\longrightarrow b
	\qquad\text{almost surely}\,.
\]

Our statistician observes only the retained prices and
realised reports. Let $\IHr_n$ be the interim
history of the retained bourse. Because the groping
retains a bourse price before the corresponding
coin is tossed,
\[
	\PP(C_{T_n}=+\mid\IHr_n)
	=\PP(C_{T_n}=-\mid\IHr_n)=\tfrac12,
	\qquad
	\E[\ZBr_n\mid\IHr_n]=\mg(\BPr_n)\,.
\]
By continuity, $\zdc{\pm}(b)=\pm d$ and $\mg(b)=0$
give
\[
	\norm{\ZBr_n-\mg(\BPr_n)}_\infty
	\longrightarrow\norm d_\infty=\tfrac1{10}
	\qquad\text{almost surely}\,.
\]
The statistician learns the equilibrium price of
the mean economy even though the reporting noise does
not vanish and neither of the two economies clears at
that price.

To see the difference between a realised report and the mean report,
take $T_1=1$ and $P_1=b$.
The first report is $d$ or $-d$, so the statistician's
next prediction is $e_1$ or $e_2$, each with probability
one half. Had the statistician observed the mean report
$\mg(b)=0$, the next prediction would have been $b$ itself.

\appendix

\section{Walras's bourse}
\label{app:inferred}

\begin{proof}[Proof of Lemma~\ref{com:whole}]
	For every $B\ge\beta$, define
	\[
		\zdB{B}(p)=
		\{y\in\R^\ell\colon
		\norm{y}_\infty\le B,\ p\cdot y\le0\}
		\qquad \text{for every } p\in S\,.
	\]
	This correspondence has a compact graph and nonempty convex
	values and satisfies Walras's law. By \eqref{eq:walras} and
	\eqref{eq:noise-moment}, almost surely
	$\EZB_t\in\zdB{B}(P_t)$ at every date, so $\zdB{B}$ is consistent
	with the bourse. Because $0\in\zdB{B}(p)$ for every $p\in S$,
	we have $\WW(\zdB{B})=S$. If $C>B$, then $-C\one$ belongs
	to $\zdB{C}(p)$ but not to $\zdB{B}(p)$, so different values
	of $B$ give different economies.
\end{proof}

\begin{lemma}[Exploration set]
	\label{lem:exploration}
	Let $(V_t)_{t\ge1}$ be random vectors in a finite-dimensional
	normed space. Suppose that, almost surely, $V_t$ belongs
	to a compact set $Q$ for every $t\ge1$. Let $\mathcal V$
	be the set of points $v$ such that, for every $\epsilon>0$,
	\[
		\PP\bigl(\norm{V_t-v}<\epsilon\text{ for infinitely many }t\bigr)>0\,.
	\]
	The set $\mathcal V$ is a nonempty compact subset of $Q$,
	and
	\[
		\dist(V_t,\mathcal V)\longrightarrow0\qquad\text{almost surely}\,.
	\]
	It is the smallest closed set that almost surely contains
	every cluster point of $(V_t)$.
	If $V_t\to V_\infty$ almost surely, then $\mathcal V$ is
	the support of the distribution of $V_\infty$.
\end{lemma}

\begin{proof}
	Fix a countable base and let $\mathscr B_0$ consist of its
	members $B$ such that
	$\PP(V_t\in B\text{ for infinitely many }t)=0$.
	By definition,
	\[
		\mathcal V^c=\bigcup_{B\in\mathscr B_0}B\,.
	\]
	The set $\mathcal V$ is therefore closed. Every point outside $Q$
	has a neighbourhood disjoint from $Q$, which almost surely no
	$V_t$ visits, so $\mathcal V\subseteq Q$ and $\mathcal V$ is compact.

	Because $\mathscr B_0$ is countable, almost surely each
	of its members is visited only finitely often.
	On this event every cluster point of $(V_t)$ belongs to
	$\mathcal V$. Compactness of $Q$ ensures that a cluster point exists
	and that $\dist(V_t,\mathcal V)\to0$.
	In particular, $\mathcal V$ is nonempty.

	Let $F$ be a closed set that almost surely contains every
	cluster point of $(V_t)$. Compactness of $Q$ gives
	$\dist(V_t,F)\to0$ almost surely. For any $v\notin F$,
	a sufficiently small neighbourhood of $v$ is therefore
	visited only finitely often almost surely.
	Hence $v\notin\mathcal V$, proving $\mathcal V\subseteq F$.

	If $V_t\to V_\infty$ almost surely, then a closed set contains
	every cluster point almost surely exactly when it contains
	$V_\infty$ almost surely. The smallest such closed set is
	the support of the distribution of $V_\infty$.
\end{proof}

Let $\GS$ be the exploration set of the pairs $(P_t,\EZB_t)$, the set
$\mathcal V$ of Lemma~\ref{lem:exploration} for $V_t=(P_t,\EZB_t)$,
and write
\[
	\GS(p)=\{y\in\R^\ell\colon(p,y)\in\GS\}
	\qquad\text{for every }p\in S\,.
\]
By \eqref{eq:noise-moment} and Lemma~\ref{lem:exploration},
$\ES$ and $\GS$ are nonempty compact subsets of $S$ and
$S\times[-\beta,\beta]^\ell$, respectively.

\begin{lemma}[Bourse economy]
	\label{lem:inferred}
	For Walras's bourse, $\GS(p)$ is nonempty if and only if
	$p\in\ES$. The correspondence $\mzb$ is an economy on
	$\ES$ with a compact graph.
	There are consistent economies $\zde{1/n}$ on $S$,
	with compact graphs and values decreasing with $n$, such that
	\[
		\mzb(p)=\conv\GS(p)=\bigcap_{n\ge1}\zde{1/n}(p)
		\qquad\text{for every }p\in\ES\,.
	\]
\end{lemma}

\begin{proof}
	\emph{Step 1. The joint exploration set.}
	Because the interim expected reports are bounded, the
	compact projection of $\GS$ onto $S$ contains every
	price cluster point almost surely. Conversely,
	$\ES\times\R^\ell$ contains every joint cluster point
	almost surely. The minimality assertion of
	Lemma~\ref{lem:exploration} therefore identifies that
	projection with $\ES$.

	Walras's law and consistency likewise imply that $\GS$
	is contained in the closed set
	$\{(p,y)\colon p\cdot y\le0\}$ and in the closed graph
	of every consistent economy. Walras's law holds
	on $\GS$, and convexity gives
	\[
		\conv\GS(p)\subseteq\mzb(p)\qquad\text{for every }p\in\ES\,.
	\]

	\medskip\noindent
	\emph{Step 2. Consistent approximations.}
	For $0\le\epsilon\le1$ and $p\in S$, define
	\[
		\zde{\epsilon}(p)
		=\conv\bigl\{
		y-\max\{0,p\cdot y\}\one\colon
		\dist((p,y),\GS)\le\epsilon+\dist(p,\ES)
		\bigr\}\,,
	\]
	using Euclidean distance on the product space.
	The generating set is nonempty. If $q\in\ES$ is nearest
	to $p$ and $y\in\GS(q)$, then
	$\dist((p,y),\GS)\le\norm{p-q}=\dist(p,\ES)$.
	The values are convex, satisfy Walras's law, and
	decrease as $\epsilon$ decreases.

	The triples $(\epsilon,p,y)$ satisfying the defining distance
	constraint form a compact set. The adjustment
	$y-\max\{0,p\cdot y\}\one$ is continuous in $(p,y)$, so, by
	Carath\'eodory's theorem, the correspondence
	$(\epsilon,p)\mapsto\zde{\epsilon}(p)$ has a compact graph.
	In particular, each $\zde{\epsilon}$ is an economy
	on $S$ with a compact graph.

	Fix $0<\epsilon\le1$. Lemma~\ref{lem:exploration} gives
	\[
		\dist\bigl((P_t,\EZB_t),\GS\bigr)\longrightarrow0
		\qquad\text{almost surely}\,.
	\]
	Eventually, $\EZB_t$ therefore satisfies the defining
	distance constraint at $P_t$. Its adjustment is itself,
	because $P_t\cdot\EZB_t\le0$. Hence
	$\EZB_t\in\zde{\epsilon}(P_t)$ for all but finitely many
	$t$ almost surely, proving consistency.

	\medskip\noindent
	\emph{Step 3. Identification.}
	For $p\in\ES$, the defining constraint at $\epsilon=0$
	is precisely $(p,y)\in\GS$. Walras's law on $\GS$
	therefore gives $\zde{0}(p)=\conv\GS(p)$.
	Nestedness and closedness of the joint graph imply
	\[
		\bigcap_{n\ge1}\zde{1/n}(p)=\zde{0}(p)=\conv\GS(p)
		\qquad\text{for every }p\in\ES\,.
	\]
	Consistency places $\mzb(p)$ inside this intersection,
	and Step~1 gives the reverse inclusion.
	This shows that $\mzb=\zde{0}|_{\ES}$.
	Because $\ES$ is compact, $\mzb$ is an economy on $\ES$
	with a compact graph.
\end{proof}

\begin{proof}[Proof of Lemma~\ref{lem:bourse}]
	The set $\ES$ is nonempty and compact by
	Lemma~\ref{lem:exploration}. By Lemma~\ref{lem:inferred},
	$\mzb$ is an economy on $\ES$.
\end{proof}

\begin{proof}[Proof of Proposition~\ref{lem:construct}]
	Let $\zde{1/n}$ be the consistent economies supplied by
	Lemma~\ref{lem:inferred}.
	For $p\in\WS\cap\ES$, the sets
	$\zde{1/n}(p)\cap(-\R^\ell_+)$ are nonempty, nested,
	and compact. Their intersection
	$\mzb(p)\cap(-\R^\ell_+)$ is therefore nonempty.
	The reverse inclusion follows from the definition of
	$\mzb$, so
	\[
		\WW(\mzb)=\WS\cap\ES\,.
	\]

	Let $p\notin\ES$. Choose $h$ with $p_h<1$ and a
	continuous $\theta\colon S\to[0,1]$ equal to $1$ at $p$
	and to $0$ on a neighbourhood of $\ES$.
	Define
	\[
		\zdcut(q)
		=(1-\theta(q))\zde{1}(q)
		+\theta(q)(e_h-q_h\one)\,.
	\]
	This is an economy with a compact graph.
	Lemma~\ref{lem:exploration} gives $\theta(P_t)=0$
	eventually almost surely, so $\zdcut$ is consistent.
	Its only value at $p$ has $h$th coordinate $1-p_h>0$.
	Hence $p\notin\WS$, proving $\WS\subseteq\ES$ and
	the asserted identity.

	By Lemma~\ref{lem:inferred}, the set
	\[
		\operatorname{graph}(\mzb)
		\cap\bigl(\ES\times(-\R^\ell_+)\bigr)
	\]
	is compact. Its projection onto $S$ is $\WS$, so
	$\WS$ is compact.

	Finally, take the deterministic bourse $P_t=e_2$ and
	$\ZB_t=e_1$ for every $t\ge1$. Walras's law and the
	moment condition hold, while
	Lemma~\ref{lem:inferred} gives
	$\ES=\{e_2\}$ and $\mzb(e_2)=\{e_1\}$.
	Thus $\WS=\varnothing$.
\end{proof}
\begin{proof}[Proof of Lemma~\ref{com:single}]
	For every $p\in\ES$, the set $\mzb(p)$ is
	nonempty by Lemma~\ref{lem:bourse} and is contained in
	$\zd(p)$ by the definition of the bourse economy.
	Because $\zd(p)$ is a singleton, $\mzb(p)=\zd(p)$.
	Proposition~\ref{lem:construct} therefore gives
	\[
		\WS=\WW(\mzb)=\WW(\zd)\cap\ES\,.\qedhere
	\]
\end{proof}

\section{Our statistician}
\label{app:statistician}

\begin{lemma}
	\label{lem:predictor1}
	For every history of length $t\ge1$, the correspondence
	$\mzbf_t\colon S\too\R^\ell$
	has a compact graph and nonempty convex values, and
	\[
		p\cdot y=0
		\quad\text{for every }p\in S
		\text{ and every }y\in\mzbf_t(p)
		\qquad\text{(Walras's law with equality)}\,.
	\]
\end{lemma}

\begin{proof}
	Fix a history of length $t\ge1$.
	Each value of $\mzbf_t$ is the convex hull of a
	nonempty finite set, and is therefore nonempty and convex.
	For every $p\in S$, we have $p\cdot\one=1$, so
	\[
		p\cdot\bigl(\LZB_t(P_i)
		-(p\cdot\LZB_t(P_i))\one\bigr)=0
		\qquad\text{for every }i=1,\ldots,t\,.
	\]
	Walras's law follows by linearity.

	The finitely many vectors in the defining formula depend
	continuously on $p$. Because $S$ is compact,
	the graph of $\mzbf_t$ is bounded.
	Let $(p_n,v_n)\to(p,v)$ be a convergent sequence in the graph.
	For every $n\ge1$, express $v_n$ as a convex combination
	indexed by all $t$ observations, assigning coefficient zero
	to every observation whose bourse price is not nearest to $p_n$.
	Pass to a subsequence along which all coefficients converge.
	Their limits are nonnegative and sum to one.
	If a coefficient has a positive limit, then its observed price
	is nearest to $p_n$ eventually, and hence to $p$, by
	continuity of distances.
	Passing to the limit in the convex combinations gives
	$v\in\mzbf_t(p)$.
	The graph is therefore closed and hence compact.
\end{proof}

\begin{lemma}
	\label{lem:predictor}
	For every history of length $t\ge1$,
	$\WSf_t$ is nonempty and compact.
\end{lemma}

\begin{proof}
	Fix a history of length $t\ge1$, with distinct observed prices
	$q_1,\ldots,q_n$. A common positive rescaling of the reports
	leaves $\WSf_t$ unchanged, so assume that all local
	means lie in $[-1,1]^\ell$.
	Let $L$ have columns $\LZB_t(q_j)$ and put
	\[
		Q_{j,h}=\frac13\bigl(\norm{q_j}^2-2q_{j,h}+1\bigr)\,.
	\]
	Here $0\le Q_{j,h}<1$, and
	\[
		3(Qp)_j=\norm{q_j-p}^2+1-\norm{p}^2
		\qquad\text{for every }p\in S\,.
	\]

	Write $|x|$ for the coordinate sum of a nonnegative vector.
	Let $u\in\R^n$, $w\in\R^\ell$, and let $\one_n$ denote
	the vector of $n$ ones. Here $0\le a\perp b\ge0$ means
	$a,b\ge0$ and $a\cdot b=0$. Consider the linear complementarity problem
	\[
		0\le u\perp(2|u|-1)\one_n+Qw\ge0,
		\qquad
		0\le w\perp(2|w|-1)\one-Lu\ge0\,.
	\]
	Its matrix is strictly copositive, because for every
	nonzero $(u,w)\ge0$ its quadratic form satisfies
	\[
		2|u|^2+u\cdot Qw-w\cdot Lu+2|w|^2
		\ge2|u|^2+2|w|^2-|u||w|>0\,.
	\]
	Lemke's algorithm therefore produces a solution
	\citep{lemke1965,cottlepangstone1992}.
	Neither block vanishes. Complementarity would force the
	other to have coordinate sum $1/2$, contradicting the
	inequalities in the vanished block.

	Put $\vartheta=u/|u|$, $p=w/|w|$ and $v=L\vartheta$.
	Complementarity makes $\vartheta$ supported on observed
	prices nearest to $p$, and $p$ supported on coordinates
	maximising $v_h$. Hence $p\cdot v=\max_hv_h$ and
	\[
		v-(p\cdot v)\one
		\in\mzbf_t(p)\cap(-\R^\ell_+)\,,
	\]
	so $p\in\WSf_t$.

	Finally, $\WSf_t$ is compact as the projection of
	the compact set
	$\operatorname{graph}(\mzbf_t)
		\cap(S\times(-\R^\ell_+))$
	onto the price coordinates.
\end{proof}

\begin{lemma}
	\label{lem:position}
	Fix $t\ge1$. If $\HH_t$ has a density with respect to relative
	Lebesgue measure on $(S\times\R^\ell)^t$, then almost surely no
	observed price belongs to $\WSf_t$ and the minimiser in
	\eqref{eq:rule} is unique.
\end{lemma}

\begin{proof}
	The observed prices are almost surely distinct and strictly
	positive. At an observed
	price $P_i$, the correspondence $\mzbf_t$ is therefore a
	singleton. If $P_i$ clears, then strict positivity of $P_i$ and
	Walras's law with equality make its unique vector zero. In that case
	$\LZB_t(P_i)$ has equal coordinates, which requires
	\[
		\sum_{s\in A}(\ZB_{s,1}-\ZB_{s,2})=0
		\quad\text{for some nonempty }A\subseteq\{1,\ldots,t\}\,.
	\]
	These are finitely many nontrivial linear equations in the
	reports, each a null event under the density assumption.
	Almost surely, no observed price clears, and compactness
	of $\WSf_t$ makes the minimum in \eqref{eq:rule} positive.

	Let $x$ be a minimiser, put $H=\{h\colon x_h>0\}$, and let $F_H$
	be the affine hull of the corresponding face of $S$.
	Choose a convex combination $v$ of the local means at the
	observed prices nearest to $x$ such that
	$v-(x\cdot v)\one\le0$.
	Walras's law with equality implies $v_h=x\cdot v$ for every
	$h\in H$, and
	hence $p\cdot v=x\cdot v$ for every $p\in F_H$.

	Choose an observed price $P_i$ nearest to $x$. In $F_H$,
	impose the equations
	$\norm{p-P_j}^2=\norm{p-P_i}^2$ for every other observed
	price $P_j$ nearest to $x$.
	Every sufficiently nearby solution has support $H$ and
	the same nearest observed prices as $x$, and hence clears.
	The minimiser $x$ locally minimises squared distance to $P_i$ on
	this affine space, and is therefore the orthogonal projection
	of $P_i$ onto it.

	Retain a maximal set of these equations whose linear parts
	are independent on $F_H$, and let $I$ consist of their
	indices together with $i$.
	The solution space is unchanged, and every point of it is
	equidistant from the observed prices indexed by $I$.
	The pair $(I,H)$ determines the projection and its squared
	distance $f_{I,H}$.
	Solving the linear projection equations shows that $f_{I,H}$
	is rational in the observed prices wherever these bisectors
	are independent.

	Only nonzero candidate functions can attain the positive
	minimum. Take two different pairs $(I,H)$ and $(J,M)$ with
	such functions, at observed prices where both systems are independent.
	Suppose that $H\ne M$. Interchange the pairs if necessary and choose
	$h\in M\setminus H$.
	Contract all observed prices towards the $h$th vertex $e_h$ of
	$S$.
	The linear parts of the bisectors are rescaled, so
	independence is preserved.
	Because the contraction preserves $F_M$, the function $f_{J,M}$
	tends to zero by similarity.
	Every point of $F_H$ has $h$th coordinate zero, so
	$f_{I,H}$ stays bounded away from zero.

	Suppose that $H=M$. Interchange the pairs if necessary and
	choose $j\in I\setminus J$.
	Keep $P_j$ fixed and contract every other observed price
	towards a vertex of the face indexed by $H$.
	An initially nonzero minor of either bisector coefficient
	matrix is a nonzero polynomial in the contraction factor.
	Both systems are therefore independent for every sufficiently
	small positive factor, and $f_{J,H}$ tends to zero by similarity.
	If $I$ contains another index $i$, then equidistance gives
	\[
		f_{I,H}\ge\frac14\norm{P_i-P_j}^2\,.
	\]
	The right-hand side has a positive limit because $P_j\gg0$.
	If $I=\{j\}$, then $H\ne\{1,\ldots,\ell\}$ and
	$f_{I,H}=\dist(P_j,F_H)^2>0$ remains fixed.

	The two functions are therefore not identical.
	Their equality requires the vanishing of a nonzero polynomial
	in the affine coordinates of the observed prices, and so is
	a null event.
	There are finitely many pairs, each determining one candidate
	point. The minimiser is therefore almost surely unique.
\end{proof}

\begin{lemma}
	\label{lem:computation}
	For every history of length $t\ge1$, the prediction
	$\hat p_{t+1}$ can be computed exactly by arithmetic operations
	and comparisons whose number is polynomial in $t$ for fixed
	$\ell$. The prediction $\hat p_{t+1}$ is therefore a Borel
	function of $\HH_t$.
\end{lemma}

\begin{proof}
	Walras's law with equality makes a nonpositive fitted vector zero
	wherever the price is positive. A price clears precisely when
	some convex combination of the local means at its nearest
	observations has maximal coordinates in every market with a
	positive price. Clearing therefore depends only on the support
	of the price and its nearest observations.

	At a minimiser, take the affine hull of the face whose relative
	interior contains it and impose the bisectors of all its nearest
	observations. Every sufficiently nearby solution has the same
	support and nearest observations, and therefore clears.
	The minimiser is consequently the orthogonal projection of a
	nearest observed price onto this affine space.
	At most $\ell-1$ independent bisectors determine the same
	affine space.

	Enumerate every nonempty face of $S$ and every
	nonempty set of at most $\ell$ observations.
	Intersect the affine hull of the face with the bisectors
	of the chosen observed prices and project one of them onto the
	intersection by linear elimination.
	Discard systems without a solution and projections outside
	$S$.
	There are $O(t^\ell)$ candidates, and the list contains
	every minimiser.

	For every candidate $p$, find all its nearest observations.
	Their defining vectors in $\mzbf_t(p)$ lie in the
	hyperplane orthogonal to $p$.
	Carath\'eodory's theorem therefore reduces clearing to tests
	on sets of at most $\ell$ such vectors.
	Each test is a linear feasibility problem in at most $\ell$
	convex weights. Its feasible set is compact, so feasibility
	is decided by enumerating possible vertices and using
	linear elimination.

	There are $O(t^\ell)$ tests per candidate, each requiring
	a number of operations and comparisons depending only on
	$\ell$.
	The local means, distance comparisons and prescribed tie
	rules also require polynomially many arithmetic operations
	and comparisons.
	Comparing the clearing candidates' nearest squared distances
	and applying the tie rules gives $\hat p_{t+1}$ exactly.

	For fixed $t$, a function computed by a bounded number of
	arithmetic operations and comparisons is rational on each of
	finitely many sets defined by polynomial equations and
	inequalities. It is therefore Borel.
\end{proof}

\section{Learning}
\label{app:learning}

We prove Theorems~\ref{thm:hand}, \ref{thm:adaptive}
and~\ref{thm:selection} and the lemmas of
Section~\ref{sec:studies}.

\begin{proof}[Proof of Lemma~\ref{exa:studies}]
	Let $K$ be a compact set meeting every value of $\zd$.
	Because $\zd$ has a closed graph, the correspondence
	$p\mapsto\zd(p)\cap\conv K$ has a compact graph and
	nonempty convex values and satisfies Walras's law.
	Every bourse consistent with this restriction is consistent
	with $\zd$, so we may assume that $\zd$ has a compact graph.

	Choose a Borel selection $f$ of $\zd$, and put
	$B=\sup_{p\in S}\norm{f(p)}_\infty<\infty$.
	Let the prices $P_t$ be independent and uniformly
	distributed on $S$, and set
	\[
		\ZB_t=f(P_t)
		\qquad\text{for every }t\ge1\,.
	\]
	The reports are $\IH_t$-measurable, so
	$\EZB_t=f(P_t)\in\zd(P_t)$ at every date. Walras's law
	therefore holds, and
	\[
		\E[\norm{\ZB_t}_\infty^{\ell+1}\mid\IH_t]
		=\norm{f(P_t)}_\infty^{\ell+1}
		\le B^{\ell+1}\,.
	\]
	Thus the process is Walras's bourse, with
	$\omega=B^{\ell+1}$, and is consistent with $\zd$.

	Every nonempty relatively open subset of $S$ has positive
	probability under the uniform distribution. Independence
	and the Borel--Cantelli lemma imply that each member of a
	countable base of nonempty relatively open sets is visited
	infinitely often almost surely. Intersecting these
	probability-one events shows that every neighbourhood of
	every price is visited infinitely often almost surely.
	Hence $\SP=S$.

	Finally, consider any bourse retained from this study.
	Its interim history is
	\[
		\IHr_n
		=\bigl((P_{T_j},\ZB_{T_j})_{j<n},P_{T_n}\bigr)\,.
	\]
	Because $\ZB_{T_n}=f(P_{T_n})$ is
	$\IHr_n$-measurable,
	\[
		\E[\ZB_{T_n}\mid\IHr_n]
		=f(P_{T_n})\in\zd(P_{T_n})
		\qquad\text{almost surely for every }n\ge1\,.
	\]
	Thus $\zd$ is consistent with every such retained bourse.
\end{proof}

For a history of length $t$, put
$I_t(p)=\argmin_{i\le t}\norm{p-P_i}$ and
\[
	\mathcal N_{t,i}=\{s\le t\colon\norm{P_s-P_i}^2\le r_{P_i}\},
	\qquad
	k_{t,i}=\#\mathcal N_{t,i}\,.
\]
We call $\mathcal N_{t,i}$ the \emph{selected neighbourhood} of $P_i$.
The local mean $\LZB_t(P_i)$ is the mean of the reports
at the dates in $\mathcal N_{t,i}$.

\begin{lemma}[Locality]
	\label{lem:locality}
	Let $p\in S$ be a cluster point of $(P_t)$,
	and let $x_t\to p$ along a subsequence. Along that subsequence,
	uniformly over $i\in I_t(x_t)$,
	\[
		k_{t,i}\longrightarrow\infty,
		\qquad
		\max_{s\in\mathcal N_{t,i}}\norm{P_s-x_t}\longrightarrow0\,.
	\]
\end{lemma}

\begin{proof}
	Fix $j\ge1$, and let $\ud_t$ be the distance from $x_t$ to
	the $j$th nearest of $P_1,\ldots,P_t$, counting
	multiplicities. Because $p$ is a cluster point, $\ud_t\to0$
	along the subsequence. For every $i\in I_t(x_t)$, at least
	$j$ observations lie within $2\ud_t$ of $P_i$. Minimality gives
	\[
		r_{P_i}+\gamma/k_{t,i}\le4\ud_t^2+\gamma/j\,.
	\]
	It follows that
	\[
		\max_{s\in\mathcal N_{t,i}}\norm{P_s-x_t}
		\le3\ud_t+\sqrt{\gamma/j},
		\qquad
		\gamma/k_{t,i}\le4\ud_t^2+\gamma/j\,.
	\]
	Let $t\to\infty$ along the subsequence and let $j\to\infty$ afterwards.
\end{proof}

\begin{lemma}[Mean noise]
	\label{lem:noise}
	Almost surely, for every $\epsilon>0$ there is $k_0$ such
	that, for every $t\ge1$ and every $i\le t$ with
	$k_{t,i}\ge k_0$,
	\[
		\left\|\frac1{k_{t,i}}
		\sum_{s\in\mathcal N_{t,i}}\NZB_s\right\|_\infty\le\epsilon\,.
	\]
\end{lemma}

\begin{proof}
	Fix $\epsilon>0$ and choose $a$ with $\ell/\nu<a<1$.
	Let $n$ range over $2,4,8,\ldots$, and put $b_n=n^a$.
	Constants $C,c>0$ may depend on the fixed parameters and on
	$\epsilon$, and may change between displays.

	\medskip\noindent
	\emph{Step 1. Count the relevant observations.}
	Fix a selected neighbourhood with $n/2\le k_{t,i}<n$,
	and write $k=k_{t,i}$ and $r=r_{P_i}$.
	Let $m$ count the observations through date $t$ whose squared
	distance from $P_i$ is at most $r+\gamma/(2n)$.
	If $m\ge2n$, then the largest observed squared distance $u$ in
	this expanded ball would satisfy
	\[
		u+\frac{\gamma}{m}
		\le r+\frac{\gamma}{n}
		<r+\frac{\gamma}{k}\,,
	\]
	contrary to the choice of $r$. Thus $m<2n$.

	Partition $S$ into at most $Cn^{\ell-1}$ deterministic
	Borel cells of diameter at most $\gamma/(4\sqrt2\,n)$.
	For $p,q\in S$,
	\[
		\bigl|\norm{p-P_i}^2-\norm{q-P_i}^2\bigr|
		\le2\sqrt2\,\norm{p-q}\,.
	\]
	Every cell meeting the selected ball therefore lies in the
	expanded ball. Each selected observation is consequently
	among the first $2n$ visits to its cell.
	Let $J_n$ consist of the dates that are among the first
	$2n$ visits to their respective cells. It follows that
	\[
		\#J_n\le Cn^\ell,
		\qquad
		\mathcal N_{t,i}\subseteq J_n
		\quad\text{whenever }n/2\le k_{t,i}<n\,.
	\]
	Whether $s\in J_n$ is determined by $\IH_s$.

	\medskip\noindent
	\emph{Step 2. Truncate and centre the noise.}
	The conditional Markov inequality gives
	\[
		\PP\bigl(\norm{\NZB_s}_\infty>b_n
		\text{ for some }s\in J_n\bigr)
		\le\kappa b_n^{-\nu}\E[\#J_n]
		\le Cn^{\ell-a\nu}\,.
	\]
	Put
	\[
		\TNZB_s^{(n)}
		=\NZB_s\mathbf1_{\{\norm{\NZB_s}_\infty\le b_n\}}
		-\E\!\left[
			\NZB_s\mathbf1_{\{\norm{\NZB_s}_\infty\le b_n\}}
			\mid\IH_s
			\right]\,.
	\]
	These vectors have conditional mean zero given $\IH_s$
	and satisfy $\norm{\TNZB_s^{(n)}}_\infty\le2b_n$.
	Because $\nu>\ell\ge2$, \eqref{eq:noise-moment} gives,
	for every coordinate $h$,
	\[
		\E\bigl[(\TNZB_{s,h}^{(n)})^2
			\mid\IH_s\bigr]\le\kappa^{2/\nu}\,.
	\]
	Moreover, $\E[\NZB_s\mid\IH_s]=0$ implies
	\[
		\left\|
		\E\!\left[
			\NZB_s\mathbf1_{\{\norm{\NZB_s}_\infty\le b_n\}}
			\mid\IH_s
			\right]
		\right\|_\infty
		\le\kappa b_n^{1-\nu}\,.
	\]

	\medskip\noindent
	\emph{Step 3. Bound the centred sums.}
	We represent the selected neighbourhoods by a deterministic
	family of balls.
	If $n/2\le k_{t,i}<n$ and $k_{t,i}<t$, then the
	largest-minimiser rule makes the gap from the selected squared
	radius to the next distinct observed squared distance greater than
	\[
		\frac{\gamma}{k_{t,i}(k_{t,i}+1)}
		\ge\frac{\gamma}{n^2}\,.
	\]
	Choose a deterministic maximal
	$\gamma/(64n^2)$-separated set of centres in $S$, and take
	closed balls with these centres and squared radii on the same
	mesh in $[0,2]$, including $2$.
	Intersect the balls with $S$ and add $S$ itself to obtain
	$\mathscr A_n$, with $\#\mathscr A_n\le Cn^{2\ell}$.
	Rounding the centre and the midpoint of the gap to these grids
	has combined error less than $\gamma/(16n^2)$, so it preserves
	membership of every observed price. Hence
	\[
		\mathcal N_{t,i}=\{s\le t\colon P_s\in A\}
		\qquad\text{for some }A\in\mathscr A_n\,.
	\]
	The case $k_{t,i}=t$ is represented by $A=S$.

	For each $A\in\mathscr A_n$, let $M_t^A$ sum
	$\TNZB_s^{(n)}$ over the first $n$ visits to $A$,
	counting only visits through date $t$, and put $M_0^A=0$.
	Use the filtration generated successively by
	$\IH_1,\HH_1,\IH_2,\HH_2,\ldots$,
	leaving the sum unchanged when a price is revealed.
	Inclusion of the noise at date $s$ is determined by
	$\IH_s$, so these sums are martingales.
	Each coordinate has increments bounded by $2b_n$ and total
	predictable conditional variance at most $Cn$.
	Freedman's maximal inequality
	\citep[Proposition~2.1]{freedman1975}, applied to each
	coordinate and its negative, gives
	\[
		\PP\left(
		\sup_{t\ge0}\norm{M_t^A}_\infty>\epsilon n/4
		\right)
		\le C\exp\left(-\frac{cn}{1+b_n}\right)
		\le C\exp(-cn^{1-a})\,.
	\]
	The bound over all dates follows by increasing finite horizons.

	\medskip\noindent
	\emph{Step 4. Return to the original means.}
	If $\norm{\NZB_s}_\infty\le b_n$ for every $s\in J_n$,
	then every selected neighbourhood with $n/2\le k_{t,i}<n$
	and its representative $A\in\mathscr A_n$ satisfy
	\[
		\left\|
		\frac1{k_{t,i}}\sum_{s\in\mathcal N_{t,i}}\NZB_s
		\right\|_\infty
		\le
		\frac{\norm{M_t^A}_\infty}{k_{t,i}}
		+\kappa b_n^{1-\nu}\,.
	\]
	For all sufficiently large $n$, the last term is at most
	$\epsilon/2$. A violation of the asserted bound at this scale
	therefore requires either a noise exceeding $b_n$ at a date
	in $J_n$, or $\sup_t\norm{M_t^A}_\infty>\epsilon n/4$
	for some $A\in\mathscr A_n$.
	By Steps~2 and~3 and the bound on $\#\mathscr A_n$,
	the probability of any such violation is at most
	\[
		Cn^{\ell-a\nu}
		+Cn^{2\ell}\exp(-cn^{1-a})\,.
	\]
	Both terms are summable over dyadic $n$, because
	$a\nu>\ell$ and $a<1$.
	The Borel--Cantelli lemma therefore implies that, almost surely,
	for every sufficiently large dyadic $n$, the asserted bound
	holds for every $t\ge1$ and $i\le t$ with
	$n/2\le k_{t,i}<n$.
	These intervals cover all sufficiently large cardinalities,
	so there is a single $k_0$ such that the bound holds whenever
	$k_{t,i}\ge k_0$.
	Intersecting the resulting probability-one events for
	$\epsilon=1,1/2,1/3,\ldots$ proves the lemma.
\end{proof}

\begin{lemma}[Learning]
	\label{lem:learning}
	Almost surely, for every cluster point $q$ of the predictions
	$(\hat p_{t+1})_{t\ge1}$ that is a cluster point of the bourse
	prices, some $x\in\mzb(q)$ satisfies
	$x\le(q\cdot x)\one$. In particular, $q\in\WW(\mzb)$.
\end{lemma}

\begin{proof}
	Work on the probability-one event on which
	$\norm{\EZB_t}_\infty\le\beta$ for every $t$,
	every cluster point of $(P_t)$ belongs to $\ES$,
	every cluster point of $(P_t,\EZB_t)$ belongs to $\GS$,
	and the conclusion of Lemma~\ref{lem:noise} holds
	(\eqref{eq:noise-moment} and Lemma~\ref{lem:exploration}).
	Fix a common cluster point $q$ of the predictions and
	the bourse prices, and a subsequence
	$q_j=\hat p_{t_j+1}\to q$.
	By Lemma~\ref{lem:inferred},
	$Y=\mzb(q)=\conv\GS(q)$ is nonempty, compact and convex.

	Fix $\epsilon>0$. There are $T\ge1$ and $\delta>0$ such
	that $\dist(\EZB_s,Y)<\epsilon$ whenever $s\ge T$ and
	$\norm{P_s-q}<\delta$.
	Otherwise, one could choose $s_n\to\infty$ with
	$P_{s_n}\to q$ and $\dist(\EZB_{s_n},Y)\ge\epsilon$.
	By boundedness, a further subsequence would satisfy
	$\EZB_{s_n}\to y$.
	The pair $(q,y)$ would belong to $\GS$, so $y\in\GS(q)\subseteq Y$,
	contradicting $\dist(y,Y)\ge\epsilon$.

	By Lemma~\ref{lem:locality}, all prices in the
	neighbourhoods used at $q_j$ approach $q$, and the
	neighbourhood cardinalities tend to infinity,
	uniformly over $i\in I_{t_j}(q_j)$.
	At most $T-1$ observations predate $T$, and their
	proportion therefore tends to zero uniformly.
	Boundedness and convexity of $Y$ imply that the mean
	of the interim expected reports in each neighbourhood
	has distance at most $2\epsilon$ from $Y$ for every sufficiently
	large $j$, uniformly in $i$.
	The difference between this mean and $\LZB_{t_j}(P_i)$
	is the mean noise, which tends to zero uniformly by
	Lemma~\ref{lem:noise}. Because $\epsilon$ is arbitrary,
	\[
		\max_{i\in I_{t_j}(q_j)}
		\dist\bigl(\LZB_{t_j}(P_i),Y\bigr)
		\longrightarrow0\,.
	\]

	Because $q_j\in\WSf_{t_j}$, there is a convex combination
	$x_j$ of these local means satisfying
	\[
		x_j-(q_j\cdot x_j)\one\le0\,.
	\]
	Convexity of $Y$ gives $\dist(x_j,Y)\to0$.
	Compactness of $Y$ therefore gives a subsequence
	converging to some $x\in Y$.
	Passing to the limit gives $x\le(q\cdot x)\one$.
	Walras's law gives $q\cdot x\le0$, so $x\le0$
	and $q\in\WW(\mzb)$.
\end{proof}
\begin{lemma}[Connectedness]
	\label{lem:connected}
	Let $(P_t,\ZB_t)_{t\ge1}$ be a sequence of observations.
	If $\norm{P_t-\hat p_t}\to0$, then the predictions have a
	connected cluster set.
\end{lemma}

\begin{proof}
	Suppose that the cluster set is disconnected, and choose
	disjoint open sets containing its two nonempty compact parts.
	The hypothesis and Lemma~\ref{lem:locality}, applied along convergent
	subsequences, imply that eventually $\hat p_{t+1}$,
	$P_{t+1}$ and all observed prices entering the local means in
	$\mzbf_t(\hat p_{t+1})$ lie in the same set.

	Both sets are visited infinitely often. Let
	$t_1<t_2<\cdots$ be the successive sufficiently late dates
	at which $\hat p_t$ and $\hat p_{t+1}$ lie in different
	sets, and put
	\[
		x_n=\hat p_{t_n+1},
		\qquad
		\ud_n=\min_{i\le t_n}\norm{x_n-P_i}\,.
	\]
	Compactness implies
	$\min_{i\le t}\norm{P_{t+1}-P_i}\to0$; otherwise a
	subsequence of $(P_t)$ would be uniformly separated.
	The hypothesis therefore gives
	\[
		\ud_n
		\le\norm{x_n-P_{t_n+1}}
		+\min_{i\le t_n}\norm{P_{t_n+1}-P_i}
		\longrightarrow0\,.
	\]

	The observations added from date $t_n+1$ through
	$t_{n+1}$ lie in the same set as $x_n$, whereas
	all observed prices entering the local means at $x_{n+1}$ lie
	in the other set. Delete the added observations.
	The nearest observed prices to $x_{n+1}$ and the
	observations in their selected neighbourhoods remain.
	Deleting observations outside a selected neighbourhood
	leaves its criterion unchanged and cannot decrease the
	criterion at any remaining radius. Its largest minimising
	radius and local mean are therefore unchanged. It follows that
	\[
		x_{n+1}\in\WSf_{t_n},
		\qquad
		\min_{i\le t_n}\norm{x_{n+1}-P_i}=\ud_{n+1}\,.
	\]
	The prediction rule implies $\ud_n\le\ud_{n+1}$.
	Because $\ud_n\to0$, every $\ud_n$ is zero. The points
	$x_n$ and $x_{n+1}$ are distinct observed prices in
	$\WSf_{t_n}$. The tie rule requires the first
	appearance of $x_{n+1}$ to precede that of $x_n$.
	The first-appearance dates therefore decrease strictly,
	a contradiction.
\end{proof}

\begin{lemma}[Retention]
	\label{lem:retention}
	Let $(P,\ZB)$ be a bourse.
	Let $T_1<T_2<\cdots$ be almost surely finite stopping
	times for the interim histories.
	The retained process $(P_{T_n},\ZB_{T_n})_{n\ge1}$
	is a bourse satisfying the moment condition with the
	same constant $\omega$.
	Its Walrasian set $\WSr$ satisfies $\WSr\subseteq\WS$.
	Its bourse economy $\mzbr$, defined on its exploration
	set $\ESr$, satisfies
	\[
		\mzbr(p)\subseteq\mzb(p)
		\qquad\text{for every }p\in\ESr\,.
	\]
\end{lemma}

\begin{proof}
	\emph{Step 1. The retained process is a bourse.}
	Its interim history is
	\[
		\IHr_n=
		\bigl((P_{T_j},\ZB_{T_j})_{j<n},P_{T_n}\bigr)\,.
	\]
	On $\{T_n=t\}$, the retained past is determined by
	$\HH_{t-1}$. Thus $\mathbf1_{\{T_n=t\}}Y$ is
	$\IH_t$-measurable for every bounded Borel function $Y$
	of $\IHr_n$. Conditioning on $\IH_t$ and summing over
	these events gives
	\[
		\E[\norm{\ZB_{T_n}}_\infty^{\ell+1}\mid\IHr_n]
		\le\omega\,.
	\]
	The retained report is therefore integrable, and the
	same argument gives its interim expected report:
	\[
		\EZB_n^{\rt}
		=\E[\ZB_{T_n}\mid\IHr_n]
		=\E[\EZB_{T_n}\mid\IHr_n]\,.
	\]
	Because $P_{T_n}$ is $\IHr_n$-measurable,
	\[
		P_{T_n}\cdot\EZB_n^{\rt}
		=\E[P_{T_n}\cdot\EZB_{T_n}\mid\IHr_n]\le0\,.
	\]
	These relations hold almost surely for every $n$,
	proving the bourse conditions with the same constant
	$\omega$.

	\medskip\noindent
	\emph{Step 2. Approximate the retained means.}
	Let $\zde{1/k}$ be the consistent economies supplied by
	Lemma~\ref{lem:inferred}. Fix $k\ge1$ and put
	\[
		f_n=\dist\bigl(
		\EZB_{T_n},\zde{1/k}(P_{T_n})\bigr)\,.
	\]
	The variables $f_n$ are uniformly bounded because
	$\EZB_t$ is bounded and $\zde{1/k}$ has a compact graph.
	Consistency and $T_n\ge n$ give $f_n=0$ eventually
	almost surely.

	Put $\bar f_n=\sup_{j\ge n}f_j$.
	The retained interim histories increase and
	$\bar f_n\downarrow0$, so
	$\E[\bar f_n\mid\IHr_n]$ is a bounded nonnegative
	supermartingale whose expectations tend to zero.
	It therefore converges almost surely to zero.
	Because $P_{T_n}$ is $\IHr_n$-measurable and distance
	to a convex set is convex, conditional Jensen's
	inequality gives
	\[
		\dist\bigl(
		\EZB_n^{\rt},\zde{1/k}(P_{T_n})\bigr)
		\le\E[f_n\mid\IHr_n]
		\le\E[\bar f_n\mid\IHr_n]
		\longrightarrow0
		\qquad\text{almost surely}\,.
	\]

	\medskip\noindent
	\emph{Step 3. Compare the bourse economies.}
	Let $\GSr$ be the exploration set of the pairs
	$(P_{T_n},\EZB_n^{\rt})_{n\ge1}$, and write
	\[
		\GSr(p)=\{y\in\R^\ell\colon(p,y)\in\GSr\}
		\qquad\text{for every $p\in S$}\,.
	\]
	By Step~2, the compact graph of each $\zde{1/k}$
	almost surely contains every cluster point of these
	pairs. Lemma~\ref{lem:exploration} therefore gives
	\[
		\GSr\subseteq\operatorname{graph}(\zde{1/k})
		\qquad\text{for every }k\ge1\,.
	\]
	Because the retained prices form a subsequence of the original
	prices, $\ESr\subseteq\ES$. Convexity and
	Lemma~\ref{lem:inferred} therefore give
	\[
		\mzbr(p)=\conv\GSr(p)
		\subseteq\bigcap_{k\ge1}\zde{1/k}(p)
		=\mzb(p)
		\qquad\text{for every $p\in\ESr$}\,.
	\]
	Finally, Proposition~\ref{lem:construct} gives
	\[
		\WSr=\WW(\mzbr)\subseteq\WW(\mzb)=\WS\,.\qedhere
	\]
\end{proof}

\begin{proof}[Proof of Theorem~\ref{thm:adaptive}]
	By Proposition~\ref{lem:construct},
	$\WS=\WW(\mzb)$ is closed and contained in $\ES$.

	Self-confirmation and compactness of $S$ imply that,
	almost surely, the prices and predictions have the same
	nonempty cluster set $\CS$.
	Lemma~\ref{lem:learning} gives $\CS\subseteq\WS$, and
	Lemma~\ref{lem:connected} gives its connectedness.

	Thus the closed set $\WS$ almost surely contains every
	cluster point of the bourse prices.
	Lemma~\ref{lem:exploration} gives $\ES\subseteq\WS$,
	and hence $\WS=\ES$.
\end{proof}

\begin{proof}[Proof of Lemma~\ref{com:disconnected}]
	Consistency gives $\WS\subseteq\WW(\zd)$, so finiteness
	and total disconnectedness pass to $\WS$.

	Suppose the bourse is self-confirming and $\WS$ is
	totally disconnected. Theorem~\ref{thm:adaptive} gives
	$\ES=\WS$ and, almost surely, a common nonempty connected
	cluster set of prices and predictions contained in $\WS$.
	This set is a singleton, so compactness of $S$ gives
	a common almost sure limit $q$.

	By Lemma~\ref{lem:exploration}, the distribution of $q$
	has support $\ES=\WS$. If this support is finite, then
	each of its points has positive probability.
\end{proof}
\begin{proof}[Proof of Lemma~\ref{com:meaningful}]
	By Lemma~\ref{lem:learning}, almost surely every common cluster
	point $q$ admits $x\in\mzb(q)$ with
	\[
		x\le(q\cdot x)\one\,.
	\]
	Walras's law gives $q\cdot x\le0$. If $q\cdot x<0$, then
	$x$ is negative in every coordinate; otherwise $x\le0$
	and $q\cdot x=0$, so $q\in\WSo$.

	If \eqref{eq:walras} holds with equality, then the closed set
	$\{(p,y)\colon p\cdot y=0\}$ contains $\GS$.
	Because $\mzb(p)=\conv\GS(p)$ by
	Lemma~\ref{lem:inferred}, the bourse economy satisfies
	Walras's law with equality. Hence
	$\WSo=\WS$, and no value
	$\mzb(p)$ contains a vector negative in every
	coordinate.
\end{proof}

\begin{proof}[Proof of Lemma~\ref{lem:study-learning}]
	Because $\SP=S$, each member of a countable base of
	nonempty relatively open subsets of $S$ is visited
	infinitely often almost surely. Intersecting these
	probability-one events shows that, almost surely,
	every point of $S$ is a cluster point of the bourse prices.

	Lemma~\ref{lem:learning} therefore implies that, almost
	surely, every cluster point of the full-history predictions
	belongs to $\WW(\mzb)$. By
	Proposition~\ref{lem:construct}, this set is $\WS$.
	Compactness of $S$ gives
	\[
		\dist(\hat p_t,\WS)\longrightarrow0
		\qquad\text{almost surely}\,.\qedhere
	\]
\end{proof}

\begin{proof}[Proof of Theorem~\ref{thm:selection}]
	Because $\SP=S$, each member of a countable base of
	nonempty relatively open subsets of $S$ is visited
	infinitely often almost surely. Intersecting these events
	gives a probability-one event on which every nonempty
	relatively open subset of $S$ is visited infinitely often.
	On this event, whenever $T_n$ is finite, the set
	$\{p\in S\colon\norm{p-\predr_{n+1}}<\tol_n\}$ is a nonempty
	relatively open neighbourhood of $\predr_{n+1}$, because
	$\tol_n>0$.
	It is therefore visited after $T_n$, so $T_{n+1}$ is finite.
	Induction from the deterministic date $T_1$ shows that
	all retained dates are almost surely finite.

	We next verify by induction that the retained dates are
	stopping times for the interim histories. This holds for
	the deterministic date $T_1$. On $\{T_n=s\}$, the retained
	observations through $T_n$ are Borel functions of $\HH_s$.
	Hence $\predr_{n+1}$ is a Borel function of $\HH_s$
	by Lemma~\ref{lem:computation}, as is $\tol_n$ by
	assumption. For $t>s$, whether $T_{n+1}=t$ is determined
	by this history and the prices $P_{s+1},\ldots,P_t$.
	Taking the union over $s<t$ shows that
	$\{T_{n+1}=t\}$ is $\IH_t$-measurable, completing
	the induction.

	By Lemma~\ref{lem:retention}, the retained process is
	Walras's bourse and $\WSr\subseteq\WS$.
	The retention rule gives, almost surely,
	\[
		\norm{\BPr_{n+1}-\predr_{n+1}}
		<\tol_n\longrightarrow0\,.
	\]
	Thus the retained bourse satisfies self-confirmation.
\end{proof}

\begin{proof}[Proof of Theorem~\ref{thm:hand}]
	The tolerance of a groping is positive, is a Borel function
	of the retained observations and hence of $\HH_{T_n}$, and
	tends to zero.
	Theorem~\ref{thm:selection} therefore gives an almost surely
	infinite, self-confirming retained bourse with
	$\WSr\subseteq\WS$.
	Theorem~\ref{thm:adaptive} gives the asserted cluster
	set relations and connectedness.
	Lemma~\ref{com:disconnected} gives convergence and the
	support of the limit when $\WSr$ is totally disconnected.

	The full-history assertion is
	Lemma~\ref{lem:study-learning}.
	The final two assertions are
	Lemmas~\ref{exa:studies} and~\ref{com:whole}.
\end{proof}

\begin{proof}[Proof of Lemma~\ref{exa:tracking}]
	Let $K$ be a compact set meeting every value of $\zd$,
	and put $B=\max_{y\in K}\norm{y}_\infty$.
	Starting at $P_1=p_1$, choose successively
	\[
		\ZB_t\in\zd(P_t)\cap K,
		\qquad
		P_{t+1}=\hat p_{t+1}\,.
	\]
	Each report can be chosen because $\zd(P_t)\cap K$ is
	nonempty, and each prediction is well defined by
	Lemma~\ref{lem:predictor}.

	The resulting process is deterministic, so
	$\EZB_t=\ZB_t\in\zd(P_t)$ at every date. Walras's law
	therefore holds, and
	\[
		\E[\norm{\ZB_t}_\infty^{\ell+1}\mid\IH_t]
		=\norm{\ZB_t}_\infty^{\ell+1}
		\le B^{\ell+1}\,.
	\]
	Thus the process is Walras's bourse, with
	$\omega=B^{\ell+1}$, and is consistent with $\zd$.
	The price rule gives the asserted exact tracking and hence self-confirmation.
\end{proof}

\begin{lemma}[Necessity of the study condition]
	\label{lem:study-necessary}
	If all retained dates of a groping at a bourse are
	almost surely finite, then the retained process is a
	self-confirming bourse and
	\[
		\varnothing\ne\CS(\BPr)\subseteq\WSr\subseteq\WS
		\qquad\text{almost surely}\,.
	\]

	If a price process $P$ satisfies $\SP(P)\ne S$, then
	there is a bourse with price process $P$ such that,
	for every groping,
	\[
		\PP\!\left(
		\begin{gathered}
				T_n=\infty\text{ for some }n,\\
				\CS(P)\nsubseteq\WS,\qquad
				\CS(\hat p)\nsubseteq\WS
			\end{gathered}
		\right)>0\,,
	\]
	where $\hat p$ denotes the full-history predictions.

	If, in addition, $\ES(P)=S$, then $\WS$ is a singleton.
\end{lemma}

\begin{proof}
	The retained dates are interim stopping times.
	Lemma~\ref{lem:retention} and the vanishing tolerances
	give a self-confirming bourse; Theorem~\ref{thm:adaptive}
	gives the first assertion.

	Suppose $\SP(P)\ne S$. Some relatively open set is
	visited only finitely often with positive probability.
	Among countably many disjoint relative balls in that
	set, choose one,
	\[
		V=\{p\in S\colon\norm{p-q_0}<r\}\,,
	\]
	for which the event
	$A=\{P_t\notin V\text{ for every }t\ge1\}$
	has positive probability.

	Choose $q_1\in S$ with
	$0<\norm{q_1-q_0}<r/4$. Let $\theta\colon S\to[0,1]$
	be $2/r$-Lipschitz, equal to one when
	$\norm{p-q_0}\le r/2$ and zero off $V$. For $j=0,1$, put
	\[
		F_j(p)=q_0+j\theta(p)(q_1-q_0),
		\qquad
		\zdc{j}(p)=F_j(p)-p
		-\bigl[p\cdot(F_j(p)-p)\bigr]\one\,.
	\]
	The maps $F_j\colon S\to S$ are contractions fixing $q_j$.
	The identities
	\[
		p\cdot\zdc{j}(p)=0,
		\qquad
		F_j(p)\cdot\zdc{j}(p)=\norm{F_j(p)-p}^2
	\]
	show that the continuous economies $\zdc{j}$ have
	$\WW(\zdc{j})=\{q_j\}$. They agree off $V$.
	By Lemma~\ref{com:single}, the noiseless bourses
	$(P_t,\zdc{j}(P_t))_{t\ge1}$ have Walrasian sets
	$\WS_j=\{q_j\}\cap\ES$.

	On $A$, their full histories and predictions coincide.
	Because $\WS_0\cap\WS_1=\varnothing$ and the prediction
	cluster set is nonempty, one of these bourses satisfies
	\[
		\PP\bigl(A\cap\{\CS(\hat p)\nsubseteq\WS\}\bigr)>0\,.
	\]
	Fix this bourse, and let $q\in V$ be its report
	function's unique equilibrium price.

	Fix any groping. If infinite retention on $A$ had
	positive probability, then conditioning on that event
	would give a self-confirming bourse with the same
	bounded, noiseless report function.
	Theorem~\ref{thm:adaptive} would force
	$\BPr_n\to q$, although every retained price lies
	outside $V$. Thus retention stops almost surely on $A$.
	On this event, $\CS(P)$ is nonempty and avoids $V$,
	whereas $\WS\subseteq\{q\}\subseteq V$.
	The asserted joint event therefore has positive
	probability. If $\ES=S$, then $\WS=\{q\}$.
\end{proof}

\section{Disaggregation and empirical invisibility}

As in Section~\ref{sec:economy}, economies in this section
are continuous excess demand functions satisfying Walras's
law with equality.

\begin{proof}[Proof of Lemma~\ref{lem:monotone}]
	Fix constants $0<a_2<a_1\le1$. We first show the following. For
	every two economies $\zd$ and $\mg$, there are a disaggregation
	$(D_1,\ldots,D_N)$ of $\zd$ and an index $M<N$ such that
	\[
		a_1\sum_{i=1}^MD_i(p)+a_2\sum_{i=M+1}^ND_i(p)=\mg(p)
		\qquad\text{for every }p\in S\,.
	\]
	That is, when the first $M$ consumers are assigned with
	probability $a_1$ and the others with probability $a_2$, the
	expected excess demand function of the consumers assigned is $\mg$.

	The functions
	\[
		\zdi=\frac{\mg-a_2\zd}{a_1-a_2}
		\qquad\text{and}\qquad
		\zdii=\frac{a_1\zd-\mg}{a_1-a_2}
	\]
	are continuous and satisfy Walras's law with equality on $S$,
	because $\zd$ and $\mg$ do. They are therefore economies. In the
	sum $\zdi+\zdii$ the terms in $\mg$ cancel, and in $a_1\zdi+a_2\zdii$
	the terms in $\zd$ cancel. We obtain
	\[
		\zdi+\zdii=\zd
		\qquad\text{and}\qquad
		a_1\zdi+a_2\zdii=\mg\,.
	\]
	By the Debreu--Sonnenschein--Mantel theorem, $\zdi$ and $\zdii$ each
	admit a disaggregation. Let $(D_1,\ldots,D_M)$ be a
	disaggregation of $\zdi$ and $(D_{M+1},\ldots,D_N)$ a disaggregation
	of $\zdii$. The first identity shows that $(D_1,\ldots,D_N)$ is a
	disaggregation of $\zd$, and the second is the asserted identity.

	Suppose that $\WW(\zd)\subseteq\WW(\zds)$, and let Walras's bourse
	belong to $\mathcal B(\zd)$. Choose a rationalisation of the bourse
	by $\zd$ whose expected excess demand function $\mg$ satisfies
	$\WW(\mg)\subseteq\WW(\zd)$. Almost surely, $\EZB_t=\mg(P_t)$ for every
	$t\ge1$.

	Apply the first step to the economies $\zds$ and $\mg$.
	It gives a disaggregation $(D_1,\ldots,D_N)$ of $\zds$
	and an index $M<N$. Let $\alpha^*\colon S\to[0,1]^N$
	be the constant function with $\alpha^*_i=a_1$ for
	$i\le M$ and $\alpha^*_i=a_2$ for $i>M$. The first step gives
	\[
		\sum_{i=1}^N\alpha^*_i(p)D_i(p)=\mg(p)
		\qquad\text{for every }p\in S\,.
	\]
	The disaggregation and $\alpha^*$ therefore rationalise
	the same bourse by $\zds$, with the same expected excess
	demand function $\mg$. Because
	$\WW(\mg)\subseteq\WW(\zd)\subseteq\WW(\zds)$,
	the bourse belongs to $\mathcal B(\zds)$. This proves
	$\mathcal B(\zd)\subseteq\mathcal B(\zds)$.

	Conversely, suppose that
	$\mathcal B(\zd)\subseteq\mathcal B(\zds)$, and let
	$\bar p\in\WW(\zd)$. Consider the constant process
	\[
		(P_t,\ZB_t)=\bigl(\bar p,\zd(\bar p)\bigr)
		\qquad\text{for every }t\ge1\,.
	\]
	Its reports are bounded and
	$\bar p\cdot\zd(\bar p)=0$, so it is Walras's bourse.
	Its interim expected reports are
	$\EZB_t=\zd(\bar p)$.
	Take any disaggregation of $\zd$ and assign every
	consumer with probability one. This rationalises the
	constant bourse with $\mg=\zd$, so it belongs to
	$\mathcal B(\zd)$ and hence to $\mathcal B(\zds)$.

	Choose a rationalisation of the constant bourse by
	$\zds$ whose expected excess demand function $\mgs$
	satisfies $\WW(\mgs)\subseteq\WW(\zds)$.
	Rationalisation gives
	$\mgs(\bar p)=\zd(\bar p)\le0$, because
	$\bar p\in\WW(\zd)$. Hence
	$\bar p\in\WW(\mgs)\subseteq\WW(\zds)$.
	This proves $\WW(\zd)\subseteq\WW(\zds)$.
\end{proof}
\section{A coin-flip example with three commodities}
\label{app:coin-economies}

\begin{proof}[Verification of the claims in
		Section~\ref{sec:three-commodities}]
	\emph{Step 1. The economies.}
	Put $h^\pm=h_0\pm h_d$. Skew-symmetry of $A$ gives
	$p\cdot h^\pm(p)=0$ and, for every $p,q\in S$,
	\[
		q\cdot h^\pm(p)+p\cdot h^\pm(q)=\norm{p-q}^2\,.
	\]
	Because $\zdc{\pm}=(1\pm\rho)h^\pm$ and
	$1\pm\rho>0$, both component economies satisfy the
	aggregate weak axiom. All three functions
	$\zdc{-},\zdc{+},\mg$ are smooth and satisfy
	Walras's law with equality.

	The formulas give
	\[
		\norm{h_0(p)}_\infty\le\frac74,\qquad
		\norm{h_d(p)}_\infty\le\frac15,\qquad
		\norm{\zdc{\pm}(p)}_\infty<\frac{39}{10}<4\,.
	\]
	If $p_h=0$, then minimisation over the other two coordinates
	gives $(h_0(p))_h\ge7/32$. Hence
	\[
		(h^\pm(p))_h\ge\frac3{160},
		\qquad
		(\mg(p))_h \ge\frac3{160}\,.
	\]
	Thus all three economies have strictly positive excess
	demand in every zero-price commodity. By Walras's law,
	their free-disposal equilibria are precisely their
	interior zeros.

	\medskip\noindent
	\emph{Step 2. Equilibrium prices.}
	Put $Q=I-b\one^\top$. If $Qy=0$ and $p\cdot y=0$
	for some $p\in S$, then $y=0$. Because $A\one=0$,
	\[
		\begin{aligned}
			Qh^\pm(p)
			 & =(\tfrac34A-I)(p-b)\pm d\,,     \\
			Q\mg(p)
			 & =(\tfrac34A-I)(p-b)+\rho(p)d\,.
		\end{aligned}
	\]
	Consequently, the component economies have the unique
	equilibrium prices $p^\pm=b\pm c$, where
	\[
		c=(I-\tfrac34A)^{-1}d
		=\frac1{215}(2,-14,12)\,.
	\]
	Both prices lie in the interior of $S$.

	A zero of $\mg$ satisfies $p-b=c\,\rho(p)$, so
	\[
		\rho(p)=
		\tanh\bigl(\tfrac{36}{43}\rho(p)\bigr)\,.
	\]
	Because $36/43<1$, this requires $\rho(p)=0$ and
	$p=b$. Conversely, $\mg(b)=0$. Thus the mean economy
	has the unique equilibrium $b$, whereas
	$\zdc{\pm}(b)=\pm d$.

	\medskip\noindent
	\emph{Step 3. Samuelson t\^atonnement.}
	For each $\zd\in\{\zdc{-},\zdc{+},\mg\}$, consider
	\[
		\dot p=\zd(p)-p(\one\cdot\zd(p))\,.
	\]
	The field is smooth and points strictly into $S$ at its
	boundary. Thus $S$ is forward invariant and trajectories
	exist for all positive times. Walras's law makes the
	stationary points precisely the zeros of $\zd$.

	The homogeneous equation $\dot\pi=\zd(p)$, with
	$p=\pi/(\one\cdot\pi)$, induces
	\[
		\dot p=
		\frac{\zd(p)-p(\one\cdot\zd(p))}{\one\cdot\pi}\,.
	\]
	For a nonzero nonnegative initial price vector,
	Walras's law keeps $\norm\pi$ constant, and
	$\norm\pi\le\one\cdot\pi\le\sqrt3\norm\pi$.
	Normalisation therefore changes only the parametrisation
	of time, by a factor bounded above and away from zero.

	Along the normalised flow, Walras's law gives
	$\frac{\ud}{\ud t}(p/\norm p)=\zd(p)/\norm p$.
	For the component economies, put
	\[
		V^\pm(p)=
		\left\|\frac p{\norm p}
		-\frac{p^\pm}{\norm{p^\pm}}\right\|^2\,.
	\]
	The identity in Step~1 gives
	$p^\pm\cdot h^\pm(p)=\norm{p-p^\pm}^2$, and hence
	\[
		\dot V^\pm(p)
		=-\frac{2(1\pm\rho(p))\norm{p-p^\pm}^2}
		{\norm{p^\pm}\norm p}<0
		\qquad\text{for every $p\ne p^\pm$}\,.
	\]
	Compactness of $S$ and this strict Lyapunov inequality
	give convergence to $p^\pm$ from every initial price
	in $S$.

	\medskip\noindent
	\emph{Step 4. Instability and cycling in the mean economy.}
	In coordinates $(p_1,p_2)$, with $p_3=1-p_1-p_2$,
	the Jacobian of the normalised mean field at $b$ is
	\[
		\frac18\begin{pmatrix}7&3\\-21&-5\end{pmatrix}\,.
	\]
	Its eigenvalues are $1/8\pm(3\sqrt3/8)i$, so $b$ is
	a hyperbolic source. No nonstationary trajectory
	converges to it.

	Choose an open neighbourhood $U$ of $b$, with closure in
	the interior of $S$, whose boundary the field crosses
	strictly outwards. The set $S\setminus U$ is compact,
	forward invariant and contains no stationary point.
	The Poincar\'e--Bendixson theorem therefore gives
	a periodic orbit.
\end{proof}

\bibliographystyle{plainnat}
\bibliography{walrasian}

\end{document}